\documentclass[10pt,letterpaper,twoside,leqno]{amsart}
\usepackage{amsfonts}
\usepackage{mathrsfs}
\usepackage{amsmath,amssymb}
\usepackage[hidelinks]{hyperref}
\usepackage{bbm}
\usepackage{color}
\numberwithin{equation}{section}
\IfFileExists{tcilatex.tex}{\input{tcilatex}}{}
\newtheorem{theorem}{Theorem}[section]
\newtheorem{proposition}[theorem]{Proposition}
\newtheorem{lemma}[theorem]{Lemma}
\newtheorem{corollary}[theorem]{Corollary}
\theoremstyle{definition}
\newtheorem{definition}[theorem]{Definition}
\newtheorem{example}[theorem]{Example}
\theoremstyle{remark}
\newtheorem{remark}[theorem]{Remark}
\newcommand{\A}{\mathcal A}
\newcommand{\Sset}{\mathscr S}
\newcommand{\Pmap}{\mathscr P}
\newcommand{\Lobs}{\mathcal L}
\newcommand{\tht}{\vartheta}

\title[Exact Inflation Entropy for Constant-Length Random Substitutions I]{Exact Inflation Entropy for Constant-Length Random Substitutions\\Part I. The Semi-Compatible Case}
\date{}
\makeatletter

\def\@maketitle{%
  \small
  \@adminfootnotes

  \begin{center}
    \vspace*{-20pt}

    {\Large\bfseries
      \MakeUppercase{\@title}\par}

    \vskip 6pt

    {\large
      Jung-Chao Ban\textsuperscript{1},
      Guan-Yu Lai\textsuperscript{2},
      and Wu-Xuan Su\textsuperscript{1}\par}

    \vskip 3pt

    {\footnotesize
      \textsuperscript{1} Department of Mathematical Sciences,
      National Chengchi University, Taipei, Taiwan\par}

    \vskip 1pt

    {\footnotesize
      \textsuperscript{2} Department of Natural Science,
      Center for General Education, Chang Gung University, Taiwan\par}

    \vskip 2pt
    {\footnotesize
      \href{mailto:jcban@nccu.edu.tw}{\texttt{jcban@nccu.edu.tw}}\quad
      \href{mailto:gylai@cgu.edu.tw}{\texttt{gylai@cgu.edu.tw}}\quad
      \href{mailto:115751004@g.nccu.edu.tw}{\texttt{115751004@g.nccu.edu.tw}}\par}

    \vskip 8pt
  \end{center}

  \@setabstract
}

\makeatother
\begin{document}
\baselineskip=1.2 \baselineskip
\begin{abstract}
For primitive semi-compatible random substitutions of constant length, we give verifiable sufficient conditions for the exact computation of inflation entropy. We classify each inflation word by the set of letters from which it can be generated. The counts of these mutually exclusive source types satisfy a finite homogeneous polynomial recurrence. Rational Perron weights define a polynomial observable whose multiplicative closure on the eventual cycle of reachable supports yields a finite logarithmic formula for entropy. An exact algorithm constructs the recurrence, detects its support cycle, and decides these closure identities; it always terminates, returning either an entropy formula or a nonzero coefficient witnessing the failure of a closure identity. A uniform covering criterion supplies a combinatorial certificate and includes the identical and disjoint set conditions as special cases. We use partial overlap to mean that neither the identical set condition nor the disjoint set condition holds. Different pairs of productions may witness the two failures. Polynomial closure also accommodates unequal covering multiplicities: we give a partially overlapping example with entropy $\frac59\log2$ and a type-ratio orbit that never repeats. Finally, in a binary example, the polynomial closure test fails and the entropy corrections are not eventually periodic. We derive a convergent entropy series with an explicit remainder bound. For the primitive semi-compatible substitutions considered here, the resulting inflation entropy equals the topological entropy of the associated subshift.
\end{abstract}

\thanks{\textbf{Keywords.} Random substitutions; symbolic dynamics; inflation entropy;
topological entropy; word complexity; polynomial recurrences.\newline
\textbf{2020 MSC.} Primary 37B10, 37B40; Secondary 68R15.}
\hypersetup{pdfauthor={Jung-Chao Ban, Guan-Yu Lai, Wu-Xuan Su}}
\maketitle

\section{Introduction}\label{sec:introduction}

A substitution replaces each letter of a finite alphabet by a word. For example, the Fibonacci substitution sends $a$ to $ab$ and $b$ to $a$. Iteration produces longer words, and the finite blocks that occur in them determine a subshift. For a primitive deterministic substitution, the number of distinct blocks of length $n$ grows at most linearly in $n$, so the subshift has zero topological entropy \cite{r1}. A random substitution keeps the same rule of concatenation but allows several images of a letter. In the random Fibonacci model, $a$ may be replaced by $ab$ or $ba$, while $b$ is replaced by $a$ \cite{r2}. Making a choice independently at each occurrence can generate several words from the same initial letter. Rust and Spindeler developed the general framework for subshifts defined by these words \cite{r3}. Mitchell \cite[Theorem 3.1]{r4} subsequently showed that the subshift of a primitive random substitution has zero topological entropy exactly when it is also the subshift of a deterministic substitution.

Related counting problems concern factor and abelian complexity of
deterministic substitutive sequences \cite{ChenWen2019,Pansiot1984,TanWenZhang2019},
entropy for tree-shifts \cite{BanChangHuWu2022,PetersenSalama2018},
and entropy for two-dimensional random substitutions \cite{FelipeMiroSilvestre2026}.
These works highlight the role of word and pattern counting in symbolic dynamics.

The same rules can describe ordered structures and the local changes that occur within them. Deterministic substitutions provide models of aperiodic order whose dynamical spectra can be studied from the substitution rule \cite{r1}. Random substitutions can model local defects in quasicrystals while retaining long-range order. For one-dimensional compatible random substitutions, diffraction describes how order and disorder are reflected in scattering \cite{r2,r5}. Substitution Markov chains also model aspects of molecular evolution \cite{r6}, and random Rauzy measures capture the effect of changing production probabilities on the associated geometric model \cite{r8}. A different source of random substitutions comes from tree shifts. For the binary hom Markov tree shift in \cite[Theorem 6.1]{r9}, the level-$n$ boundary words below a root labelled $a$ form precisely the set $\tht^n(a)$ for an associated length-two random substitution. Thus a question about the growth of tree levels becomes a question about the words generated by a substitution.

The range of dynamics that can arise from such rules is broad. Every topologically transitive one-dimensional shift of finite type is conjugate to a subshift generated by a primitive random substitution \cite{r12}. For a fixed rule, the next question is how fast the number of distinct outputs grows. Gohlke \cite[Theorem 17]{r13} starts with the words produced at each inflation level. Suppose the substitution is primitive and semi-compatible, meaning that the possible images of each letter have the same letter-count vector. For example, $ab$ and $ba$ satisfy this requirement for the images of a single letter (see 
Section \ref{sec sub n entro}). Write $N_m(a)=\#\vartheta^m(a)$, and let $\lambda>1$ and $R$ be the Perron eigenvalue and the normalized right Perron vector of the substitution matrix. If $\ell_{m,a}$ is the common length of the words in $\vartheta^m(a)$ and $E_m=\sum_{a\in\mathcal A}R_a\log N_m(a)$, then
\begin{equation*}
 s_I=\lim_{m\to\infty}\frac{\log N_m(a)}{\ell_{m,a}}
     =h_{\mathrm{top}}(X_\vartheta),\qquad
 \lambda^{-m}E_m\le s_I\le\frac{E_m}{\lambda^m-1}\quad(m\ge1).
\end{equation*}
The first limit has the same value for every initial letter. The lower estimates $s_m=\lambda^{-m}E_m$ are nondecreasing \cite[Proposition 12]{r13}. Subtracting the two bounds gives
\begin{equation*}
 0\le s_I-s_m\le \frac{s_m}{\lambda^m-1}.
\end{equation*}
Thus the distinct-word counts at any finite level give an interval for the entropy, and its width tends to zero. For substitutions of constant length $k$, one has $\lambda=k$ and $\ell_{m,a}=k^m$, as in Equation (\ref{eq:known}).

The same estimates also explain when one inflation step suffices. For each $a$, consider the descendants $\vartheta^m(u)$ of its first-step images $u\in\vartheta(a)$. If these sets coincide for every $a$ and $m\ge1$, the identical set condition gives $s_I=E_1/\lambda$. If they are pairwise disjoint for every $a$ and $m\ge1$, the disjoint set condition gives $s_I=E_1/(\lambda-1)$ \cite[Corollary 18]{r13}. Both conditions are stated in 
Definition \ref{def two conds}. The random noble Pisa family illustrates the situation between these cases, with strict first-level bounds \cite[Proposition 32]{r14}.

Mitchell extended the entropy identity to primitive random substitutions of constant length $k$. For every initial letter $a$, the limit of $k^{-m}\log N_m(a)$ exists and equals $h_{\mathrm{top}}(X_\vartheta)$, even without semi-compatibility \cite[Theorem 4.1]{r4}. His bounds use permissible letter-frequency vectors, which are limits of letter frequencies along inflation words generated from a legal letter. Under primitivity, the power $\vartheta^m$ generates the same subshift. Applying Mitchell's bounds to that power gives
\begin{equation*}
 k^{-m}M_m\le h_{\mathrm{top}}(X_\vartheta)
 \le\frac{M_m}{k^m-1},
 \qquad
 M_m=\max_{\nu}\sum_{a\in\mathcal A}\nu_a\log N_m(a),
\end{equation*}
where the maximum is over permissible letter-frequency vectors for $\vartheta^m$. The difference between the bounds tends to zero \cite[Proposition 4.6]{r4}, so both endpoints converge to the entropy. Under semi-compatibility, $R$ is the sole permissible vector, so $M_m=E_m$ and the estimates reduce to Gohlke's.

The preceding estimates count distinct outputs. Once probabilities are assigned to the images, a parallel question asks how much entropy is carried by their distribution. Primitive random substitutions with positive production probabilities give rise to ergodic frequency measures \cite{r15}. Write $D_m=\sum_{a\in\mathcal A}R_a^{\mathbf P}H(\vartheta_{\mathbf P}^m(a))$, where $H$ is Shannon entropy and $\lambda_{\mathbf P}$ and $R^{\mathbf P}$ are the Perron data of the expected substitution matrix. Gohlke, Mitchell, Rust, and Samuel \cite[Theorem 3.3]{r16} showed that
\begin{equation*}
 \lambda_{\mathbf P}^{-m}D_m-H_{\mathrm{bin}}(\lambda_{\mathbf P}^{-m})
 \le h_{\mu_{\mathbf P}}(\sigma)
 \le \frac{D_m}{\lambda_{\mathbf P}^m-1}
 \qquad(m\ge1),
\end{equation*}
where $H_{\mathrm{bin}}$ denotes binary entropy. Both bounds converge, giving $h_{\mu_{\mathbf P}}(\sigma)$ as the limit of $\lambda_{\mathbf P}^{-m}D_m$. Under the unique realisation paths condition \cite[Definition 2.6]{r16}, the concatenation map is injective for each fixed legal parent word and each iterate. The binary entropy term can then be omitted \cite[Theorem 3.5]{r16}. 
For primitive compatible substitutions, the frequency measures obtained by choosing images uniformly for successive powers have a subsequence that converges weakly to a measure of maximal entropy \cite[Theorem 4.2]{r16}. The same compatibility condition, called semi-compatibility here, also underlies the analysis of multifractal spectra in \cite{r17}.

The word counts also have a geometric interpretation when letters are assigned lengths. For primitive geometrically compatible random substitutions, Gohlke and Mitchell \cite[Theorem A]{r7} identified the limit obtained by normalizing $\log N_m(a)$ by the geometric length of the inflation words with the topological entropy of the geometric hull $Y_\vartheta$. The equality holds without recognisability. Pushforwards of a sequence of frequency measures converge weakly to a measure of maximal entropy on $Y_\vartheta$ \cite[Corollary B]{r7}. Under the additional recognisability hypothesis, uniqueness of the measure of maximal entropy on the geometric hull is characterized by inverse-time ergodicity of an associated Markov chain \cite[Theorems C and D]{r7}.

Returning to the symbolic problem, the finite-level estimates require the distinct-word counts $N_m(a)$ as inputs. The identical and disjoint cases make these counts tractable because a union of descendants can be counted by taking one set or by summing their cardinalities. Partial overlap makes this counting step more difficult.

To see why, fix an initial letter and group its outputs by the first replacement word. Then
\begin{equation*}
\vartheta^{m+1}(a)=\bigcup_{u\in\vartheta(a)}\vartheta^m(u).
\end{equation*}
If a word belongs to both $\vartheta^m(u)$ and $\vartheta^m(v)$ for distinct $u,v\in\vartheta(a)$, adding the cardinalities of the two sets counts it twice. To count the union in the presence of partial overlap, the next step is to retain the information needed to tell which outputs are shared.

For a substitution of constant length $k$, the overlap can be tracked through the source sets of equal-length blocks. A word at level $m$ can have several sources, so record the full set $\sigma_m(w)$ of letters that can produce a word $w$. Write $\Sset=2^{\mathcal A}\setminus\{\varnothing\}$ for the collection of source types and $A_m(S)$ for the number of words with source set exactly $S$. A level-$(m+1)$ word splits uniquely into $k$ blocks of length $k^m$. Given their ordered tuple of source sets $\mathbf T=(T_1,\ldots,T_k)$, the full word can come from $a$ if at least one image $b_1\cdots b_k$ of $a$ satisfies $b_i\in T_i$ at every position. Let $F(\mathbf T)$ be the set of all such letters $a$. Then Theorem \ref{thm:source} gives
\begin{equation*}
 A_{m+1}(S)=\Pmap_S(A_m)
 =\sum_{\substack{\mathbf T\in\Sset^k\\F(\mathbf T)=S}}
   \prod_{i=1}^{k} A_m(T_i),\qquad S\in\Sset.
\end{equation*}
Several first-step images can qualify for the same letter, but the tuple of block source sets contributes only once. The sum therefore counts words even when their generating histories overlap. Write $\Pmap$ for this polynomial update. The next step is to use the recurrence to evaluate the entropy limit. At level $m$, the support $\mathcal{H}_m$ is the collection of source types $S$ with $A_m(S)>0$. Only the list of types is recorded, so the same support can recur while the counts change. For a primitive semi-compatible substitution, let $N$ be the first level of the eventual support cycle and let $p$ be its period. With positive integer weights $r_a=QR_a$ and $Q=\sum_a r_a$, define
\begin{equation*}
 \ell_a(x)=\sum_{S\ni a}x(S),\qquad
 \Lobs(x)=\prod_{a\in\mathcal A}\ell_a(x)^{r_a}.
\end{equation*}
For each support $\mathcal{H}$, let $\mathcal{F}_\mathcal{H}$ be the set of nonnegative vectors whose coordinates outside $\mathcal{H}$ vanish. Suppose that, for each phase $j$, there is a constant $\lambda_j>0$ such that $\Lobs(\Pmap x)=\lambda_j\Lobs(x)^k$ for all $x\in\mathcal F_{\mathcal H_{N+j}}$. Then Theorem \ref{thm:closure} gives
\begin{equation*}
 h_{\mathrm{top}}(X_\vartheta)=s_I
 = k^{-N}E_N+
 \frac{k^{-N-1}}{Q(1-k^{-p})}
 \sum_{j=0}^{p-1}k^{-j}\log\lambda_j .
\end{equation*}
For $m=N+j$ and at every later level in the same phase, the closure identity gives $E_{m+1}=kE_m+Q^{-1}\log\lambda_j$. Thus the extra term depends only on the phase, even if the numbers of words in the individual source types continue to change. After division by $k^{m+1}$, the extra terms from successive visits to a phase form a geometric series with ratio $k^{-p}$. Summing those series gives the finite formula above. The closure identities can be tested by finitely many coefficient comparisons (Theorem \ref{thm:termination}). 
The uniform covering criterion (Theorem \ref{thm:cover}) 
recovers Gohlke's entropy formulas for the identical and disjoint set conditions in the constant-length setting (Corollary \ref{cor:two}). 
Polynomial closure can also hold under partial overlap. In Example \ref{ex:unequal}, 
covering multiplicities differ across tuples, so uniform covering fails. The polynomial identity still holds, and it gives $s_I=\frac{5}{9}\log 2$ even though the count ratio never repeats. In Theorem \ref{thm:binary}, 
direct solution of the binary recurrence instead gives an exact convergent series with a bound on its remainder.

The earlier bounds show how accurately the entropy can be estimated once the number of distinct words at a given level is known. Exact calculations for particular substitutions have also used recurrences tailored to those rules \cite[Examples 4.2 and 4.3]{r4}. The method here starts directly from the replacement words of a constant-length rule. It groups the outputs by the letters that can generate them and uses these groups to build a recurrence that counts each word once. This gives the counts needed for the earlier bounds, even when different replacements produce some of the same words. When the polynomial closure test succeeds, it also gives a finite formula for the exact entropy. In some cases, such as the binary model in Section 6, the recurrence can instead be solved directly to obtain an exact series.

Section \ref{sec:sources} introduces source types and derives the counting recurrence. Section \ref{sec:closure} states the entropy results and the finite closure test, and Section \ref{sec:proofs} gives the proofs. Section \ref{sec:examples} treats exact values with partial overlap. Section \ref{sec:binary} solves the binary model and bounds the remainder of its entropy series. Section \ref{sec:conclusion} concludes.

\section{Source types and inflation counts}\label{sec:sources}

\subsection{Substitutions and entropy}\label{sec sub n entro}
Let $\A$ be a finite nonempty alphabet, with $n=\#\A$, and let $k\ge2$ be an integer. A constant-length random substitution is a map assigning a nonempty finite set
\[
\tht(a)\subseteq\A^k
\]
to every $a\in\A$. Throughout, the elements of $\tht(a)$ are different words. They are called productions. For $u=u_1\cdots u_t$, extend the substitution by
\[
\tht(u)=\{v_1\cdots v_t:v_i\in\tht(u_i)\},
\qquad \tht(E)=\bigcup_{u\in E}\tht(u).
\]
Set $\tht^0(a)=\{a\}$. For $m\ge0$, set $\tht^{m+1}(a)=\tht^m(\tht(a))$, extending each iterate to words by concatenation and to sets by union. Every word in $\tht^m(a)$ has length $k^m$. We use natural logarithms unless a base is specified.

The substitution is semi-compatible if all words in $\tht(a)$ have the same letter-count vector, for each $a$. In that case its substitution matrix is
\[
M_{b,a}=|u|_b\quad(u\in\tht(a)),
\]
where $|u|_b$ counts the occurrences of $b$ in $u$. The substitution is primitive if some positive power of $M$ has only positive entries. For a primitive semi-compatible constant-length substitution, the Perron eigenvalue is $k$. We normalize its positive right eigenvector by
\begin{equation}\label{eq:perron}
MR=kR,\qquad R_a>0,\qquad \sum_{a\in\A}R_a=1.
\end{equation}

Let $X_\tht\subseteq\A^{\mathbb Z}$ be the subshift consisting of sequences whose finite subwords occur in substitution iterates. Its topological entropy is
\[
h_{\rm top}(X_\tht)=\lim_{t\to\infty}\frac1t\log\#\mathcal W_t(X_\tht),
\]
where $\mathcal W_t(X_\tht)$ is its set of length-$t$ words. We use the following known result in precisely this form: for primitive semi-compatible substitutions of constant length,
\begin{equation}\label{eq:known}
\lim_{m\to\infty}k^{-m}\log\#\tht^m(a)
=s_I=h_{\rm top}(X_\tht)\quad(a\in\A).
\end{equation}
This is the constant-length specialization of \cite[Theorem 17]{r13}. The notation $s_I$ denotes the common inflation entropy. Our proofs below concern finite counting recurrences and their exact evaluation; the language-entropy identification in \eqref{eq:known} is an external input.

\subsection{The source recurrence}
For every $m\ge0$, define the output union and the source set of an output by
\[
\mathcal B_m=\bigcup_{a\in\A}\tht^m(a),\qquad
\sigma_m(w)=\{a\in\A:w\in\tht^m(a)\}\quad(w\in\mathcal B_m).
\]
The source set records possible initial letters, not the number of production histories. Let
\[
\Sset=2^{\A}\setminus\{\varnothing\},\qquad
A_m(S)=\#\{w\in\mathcal B_m:\sigma_m(w)=S\}\quad(S\in\Sset).
\]
Thus $A_m=(A_m(S))_{S\in\Sset}$ is a nonnegative integer vector indexed by source types, not by letters. Write
\[
B_m=\#\mathcal B_m=\sum_{S\in\Sset}A_m(S),\qquad
N_m(a)=\#\tht^m(a)=\sum_{S\ni a}A_m(S).
\]
Here $\mathcal B_m$ is a set of distinct words, $B_m$ is its total size, and $N_m(a)$ counts the words generated from one initial letter. A word with several possible sources contributes once to $B_m$ and once to each corresponding $N_m(a)$. All these counts are positive except that an individual source coordinate $A_m(S)$ may be zero. For a general nonnegative vector $x=(x(S))_{S\in\Sset}$, the notation $x(T)$ means its coordinate indexed by the source set $T$; it is not a set of words. All levels $m$ are nonnegative integers.

For an ordered tuple $\mathbf T=(T_1,\ldots,T_k)\in\Sset^k$, define
\begin{equation}\label{eq:F}
F(\mathbf T)=\{a\in\A:\text{some }u\in\tht(a)
\text{ satisfies }u_i\in T_i\text{ for every }i\}.
\end{equation}
One production must satisfy all $k$ position constraints simultaneously. Define the polynomial map $\Pmap:[0,\infty)^{\Sset}\to[0,\infty)^{\Sset}$ by
\begin{equation}\label{eq:P}
\Pmap_S(x)=\sum_{\substack{\mathbf T\in\Sset^k\\F(\mathbf T)=S}}
\prod_{i=1}^k x(T_i),\qquad S\in\Sset.
\end{equation}
Tuples with $F(\mathbf T)=\varnothing$ do not contribute.

\begin{theorem}[Exact source counting]\label{thm:source}
For every nonempty constant-length substitution as above,
\begin{equation}\label{eq:count}
A_{m+1}=\Pmap(A_m),\qquad
A_0(S)=\begin{cases}1,&\#S=1,\\0,&\#S>1.\end{cases}
\end{equation}
More precisely, if $w\in\mathcal B_{m+1}$ is split into its $k$ consecutive subwords $w_1,\ldots,w_k$ of length $k^m$, then
\begin{equation}\label{eq:sourceidentity}
\sigma_{m+1}(w)=F(\sigma_m(w_1),\ldots,\sigma_m(w_k)).
\end{equation}
The map $\Pmap$ has nonnegative integer coefficients and is homogeneous of degree $k$.
\end{theorem}
\noindent\hyperref[proof:thm:source]{Go to proof.}\par

\begin{example}[Running example: from words to the recurrence]\label{ex:binary-source}\leavevmode

\smallskip\noindent\emph{1. Model, actual words and source counts.}
Our running example in Sections \ref{sec:sources}--\ref{sec:examples} is the following substitution:
\begin{align*}
\tht(a)=\tht(b)&=\{abcd,abdc,bacd,cdab\},\\
\tht(c)=\tht(d)&=\{abab,abba,baab,baba\}.
\end{align*}
These are sets of actual words. The four words in the first line have source $U=\{a,b\}$ at level one; the four in the second line have source $V=\{c,d\}$. Thus $u_m=A_m(U)$ and $v_m=A_m(V)$ denote numbers of words, while $U,V$ denote sets of letters. In particular $u_1=v_1=4$.

\smallskip\noindent\emph{2. Ordered source constraints and their counts.}
To build the recurrence, list ordered position constraints. A production from $a$ or $b$ has type pattern $UUVV$ or $VVUU$. A production from $c$ or $d$ has pattern $UUUU$. All other patterns fail. Explicitly,
\[
\begin{array}{cccc}
(T_1,T_2,T_3,T_4)&\text{eligible productions}&F(\mathbf T)&\text{word count}\\
(U,U,V,V)&abcd,abdc,bacd&U&u_m^2v_m^2\\
(V,V,U,U)&cdab&U&v_m^2u_m^2\\
(U,U,U,U)&abab,abba,baab,baba&V&u_m^4
\end{array}
\]
The middle column lists productions of a parent in the indicated source group. For example, in the first row, a fixed choice of four subwords can be generated by three productions of $a$ and also by three productions of $b$. Its source is still the single set $U$, and it is one word. There is no factor three or six in its count. Since division into four length-$4^m$ blocks is unique, different block choices give different words, and different rows cannot produce the same word. The first two rows therefore add, giving
\begin{equation}\label{eq:runningrec}
u_{m+1}=2u_m^2v_m^2,\qquad v_{m+1}=u_m^4,
\qquad m\ge1,\qquad (u_1,v_1)=(4,4).
\end{equation}

\smallskip\noindent\emph{3. One divided word and the resulting integer counts.}
For a concrete choice in the first row, take $w_1=abcd$, $w_2=abdc$, $w_3=abab$, $w_4=abba$. Each $w_i$ is a level-one word; $T_i=\sigma_1(w_i)$ is a set of letters, giving $(T_1,T_2,T_3,T_4)=(U,U,V,V)$. The coordinate $A_1(T_i)$ is a number, namely four for each position. The length-16 concatenation $w_1w_2w_3w_4$ has source $F(U,U,V,V)=U$. Including this choice, the first row gives $4^4=256$ distinct words. The second row gives another 256 words of source $U$, disjoint from the first row because the source of its first block is $V$. The third row gives 256 words of source $V$. Hence $(u_2,v_2)=(512,256)$ and $B_2=u_2+v_2=768$, where $B_2$ counts the output union.

The coefficient two counts two different ordered patterns, not productions. The table also proves that no other source type is produced from $U,V$; the recurrence is valid at every later level. Starting at level zero instead uses all four singleton types. The general map $\Pmap$ handles that first step automatically.
\end{example}

Define the actual support and the support update by
\begin{equation}\label{eq:support}
\mathcal{H}_m=\{S\in\Sset:A_m(S)>0\},\qquad
\Gamma(\mathcal{H})=\{F(\mathbf T):\mathbf T\in\mathcal{H}^k,\ F(\mathbf T)\ne\varnothing\}.
\end{equation}

\begin{lemma}[Finite support cycle]\label{lem:support}
Let $D=2^n-1$. Then $\mathcal{H}_{m+1}=\Gamma(\mathcal{H}_m)$, and every $\mathcal{H}_m$ covers $\A$, meaning $\bigcup_{S\in \mathcal{H}_m}S=\A$. There exist integers $N\ge0$ and $p\ge1$ with $N+p\le2^D-1$ such that $\mathcal{H}_{N+p}=\mathcal{H}_N$ and
\[
\mathcal{H}_{N+tp+j}=\mathcal{H}_{N+j}\quad(t\ge0,\ 0\le j<p).
\]
Such a pair is obtained by finitely many exact set operations.
\end{lemma}
\noindent\hyperref[proof:lem:support]{Go to proof.}\par

\begin{example}[Reading the support update]\leavevmode

\smallskip\noindent\emph{1. Model and the objects being updated.}
On $\A=\{a,b,c,d\}$, take $k=4$ and
\begin{align*}
\tht(a)=\tht(b)&=\{abcd,abdc,bacd,cdab\},\\
\tht(c)=\tht(d)&=\{abab,abba,baab,baba\}.
\end{align*}
Each production of $a,b$ has one of every letter, and each production of $c,d$ has two $a$'s and two $b$'s. Thus the substitution is semi-compatible. Its matrix and normalized Perron vector are
\[
M=\begin{pmatrix}1&1&2&2\\1&1&2&2\\1&1&0&0\\1&1&0&0\end{pmatrix},\qquad
R=(1/3,1/3,1/6,1/6)^\top.
\]
One checks $M^2>0$ and $MR=4R$, verifying primitivity and the weights.
Let $U=\{a,b\}$ and $V=\{c,d\}$. The symbol $\mathcal{H}_m$ denotes a collection of source sets, not a set of words and not a count vector. At level zero each word is just its initial letter, so
\[
\mathcal{H}_0=\{\{a\},\{b\},\{c\},\{d\}\}.
\]

\smallskip\noindent\emph{2. Compute the first two support updates.}
At level one the two production groups are disjoint. Their words have sources $U$ and $V$, respectively, so $\mathcal{H}_1=\{U,V\}$ and $A_1(U)=A_1(V)=4$. To apply $\Gamma$, consider the sixteen ordered tuples in $\mathcal{H}_1^4$. Only $UUVV,VVUU,UUUU$ have nonempty parent source, and their parent sources are $U,U,V$. Therefore
\[
\Gamma(\mathcal{H}_1)=\{U,V\}=\mathcal{H}_1,\qquad\mathcal{H}_2=\mathcal{H}_1.
\]
The union of the sets in $\mathcal{H}_1$ is $U\cup V=\A$, verifying the covering assertion of the lemma.

\smallskip\noindent\emph{3. What the indices $N,p,j$ mean.}
The first repeated support occurs at levels one and two: $N=1$ is the starting level of the cycle, $p=1$ is its period, and the only phase index is $j=0$. Thus $\mathcal{H}_{1+t}=\mathcal{H}_1$ for every integer $t\ge0$. In the bound of the lemma, $n=4$, $D=2^n-1=15$, and $N+p=2\le2^{15}-1$. Here $D$ counts possible nonempty source types, while $\mathcal H_1$ contains only two of them. The actual count vectors are already different: $A_1=(4,4)$ and $A_2=(512,256)$ on these two coordinates. Their ratios are one and two. Repetition of $\mathcal{H}_m$ records which coordinates are positive; it does not assert repetition of their values or proportions.
\end{example}

\subsection{Logarithmic counts}
Recall that $B_m$ counts the output union, whereas $N_m(a)$ counts outputs from a specified initial letter. Equal-length division gives $1\le B_{m+1}\le B_m^k$, so $k^{-m}\log B_m$ decreases to a nonnegative limit. Under the primitive semi-compatible assumptions, \eqref{eq:known} and
\[
\max_a\#\tht^m(a)\le B_m\le n\max_a\#\tht^m(a)
\]
identify that limit with $s_I$. We denote the union-count limit by $s_{\rm cnt}$. Thus
\[
s_{\rm cnt}=\lim_{m\to\infty}k^{-m}\log B_m.
\]
This definition applies even when primitivity or semi-compatibility is not assumed.

For the Perron-weighted quantities below, assume that $\tht$ is primitive and semi-compatible. Write $K_a=\#\tht(a)$ and, for $m\ge0$, set
\begin{equation}\label{eq:average}
N_m(a)=\#\tht^m(a),\qquad
E_m=\sum_aR_a\log N_m(a),\qquad E_0=0.
\end{equation}
By \eqref{eq:known}, $k^{-m}E_m\to s_I$.

\begin{lemma}[Bounded entropy corrections]\label{lem:correction}
Suppose the substitution is primitive and semi-compatible. Define
\[
D_{m,a}=\prod_b N_m(b)^{M_{b,a}},\quad
\gamma_{m,a}=\frac{N_{m+1}(a)}{D_{m,a}},\quad
\beta_m=\sum_aR_a\log\gamma_{m,a}\quad(m\ge0).
\]
Then $1\le\gamma_{m,a}\le K_a$, $0\le\beta_m\le E_1$, and
\begin{equation}\label{eq:Erec}
E_{m+1}=kE_m+\beta_m.
\end{equation}
For every $q\ge0$,
\begin{equation}\label{eq:corseries}
s_I=k^{-q}E_q+\sum_{m=q}^{\infty}k^{-m-1}\beta_m,
\qquad
0\le s_I-k^{-q}E_q\le \frac{E_1}{k-1}k^{-q}.
\end{equation}
\end{lemma}
\noindent\hyperref[proof:lem:correction]{Go to proof.}\par

\begin{example}[Reading every correction symbol in the running example]\label{ex:correction-expanded}\leavevmode
We use the same running substitution, with alphabet $\A=\{a,b,c,d\}$ and length $k=4$:
\begin{align*}
\tht(a)=\tht(b)&=\{abcd,abdc,bacd,cdab\},\\
\tht(c)=\tht(d)&=\{abab,abba,baab,baba\}.
\end{align*}
The matrix records the number of occurrences of each row letter in a production of the column letter:
\[
M=\begin{pmatrix}1&1&2&2\\1&1&2&2\\1&1&0&0\\1&1&0&0\end{pmatrix},\qquad
R=(1/3,1/3,1/6,1/6)^\top.
\]
Each production of $a,b$ has one of every letter, and each production of $c,d$ has two $a$'s and two $b$'s. Thus the substitution is semi-compatible. Since $M^2>0$, it is primitive. Direct multiplication gives $MR=4R$, and the entries of $R$ sum to one.

\smallskip\noindent\emph{1. Letter counts versus source-type counts.}
The sets $U=\{a,b\}$ and $V=\{c,d\}$ are source types. The numbers $u_m=A_m(U)$ and $v_m=A_m(V)$ count distinct words in these types, not letters or histories. From level one no other type occurs, so
\[
N_m(a)=N_m(b)=u_m,\qquad
N_m(c)=N_m(d)=v_m\quad(m\ge1).
\]
Here $N_m(a)$ is the number of different words generated from the initial letter $a$ at level $m$. At level zero $N_0(a)=1$ for every letter. The four different productions of each letter give $K_a=4$ and $N_1(a)=4$ for every $a$.

\smallskip\noindent\emph{2. What the denominator $D_{m,a}$ counts.}
Fix one production of parent $a$. At each occurrence of a letter $b$, there are $N_m(b)$ choices of a descendant word. The matrix entry $M_{b,a}$ is the number of such occurrences. Thus
\[
D_{m,a}=\prod_bN_m(b)^{M_{b,a}}
\]
counts outputs from one fixed production, using the unique equal-length block division. It does not include the union over all productions of $a$. For example, for the production $abcd$ of parent $a$,
\[
D_{1,a}=N_1(a)N_1(b)N_1(c)N_1(d)=4^4=256.
\]
For parent $c$, use its production $abab$:
\[
D_{1,c}=N_1(a)^2N_1(b)^2=4^4=256.
\]
The same values hold for parents $b,d$ by their respective columns of $M$.

\smallskip\noindent\emph{3. What $\gamma$ corrects.}
The source recurrence gives $(u_2,v_2)=(512,256)$. Thus $N_2(a)=N_2(b)=512$ and $N_2(c)=N_2(d)=256$. Dividing the full union count by the one-production count gives
\[
(\gamma_{1,a},\gamma_{1,b},\gamma_{1,c},\gamma_{1,d})
=(512/256,512/256,256/256,256/256)=(2,2,1,1).
\]
Although every parent has four productions, these factors are not all four: overlap reduces the number of distinct outputs in their union. They satisfy the lemma's bounds $1\le\gamma_{1,a}\le K_a=4$.

\smallskip\noindent\emph{4. From four corrections to $\beta_m$ and $E_m$.}
The weights are indexed by parent letters, so
\begin{align*}
\beta_1&=\tfrac13\log2+\tfrac13\log2+
\tfrac16\log1+\tfrac16\log1=\tfrac23\log2,\\
E_1&=\sum_aR_a\log4=2\log2,\\
E_2&=\tfrac23\log512+\tfrac13\log256=\tfrac{26}{3}\log2.
\end{align*}
Consequently $4E_1+\beta_1=(8+2/3)\log2=E_2$. This explicitly checks the lemma's recurrence. At $m=0$ instead, $D_{0,a}=1$, $\gamma_{0,a}=4$ for every letter, and $\beta_0=E_1=2\log2$. The initial correction and later corrections have different values.

\smallskip\noindent\emph{5. The same symbols at every later level.}
For $m\ge1$, the columns of $M$ give $D_{m,a}=D_{m,b}=u_m^2v_m^2$ and $D_{m,c}=D_{m,d}=u_m^4$. Since $u_{m+1}=2u_m^2v_m^2$ and $v_{m+1}=u_m^4$, the vector of corrections is $(2,2,1,1)$ at every such level. Hence $\beta_m=2\log2/3$ for all $m\ge1$, without assuming that $u_m/v_m$ is fixed. In the lemma's series, $q$ is a chosen starting level, while $m$ is the summation index. Taking $q=1$ gives
\[
s_I=4^{-1}E_1+\frac23\log2\sum_{m=1}^{\infty}4^{-m-1}
=\frac12\log2+\frac{1}{18}\log2=\frac59\log2.
\]
The geometric sum is $1/12$. The general error bound at $q=1$ is $0\le s_I-E_1/4\le E_1/12=\log2/6$; the computed difference $\log2/18$ satisfies it. The next theorem packages this calculation into a polynomial identity on a whole coordinate face.
\end{example}

\section{Main results and finite termination}\label{sec:closure}

\subsection{The entropy observable}
We continue to use the source-coordinate vector $x=(x(S))_{S\in\Sset}$ from Section~\ref{sec:sources}. Define the letter-count observable
\begin{equation}\label{eq:ell}
\ell_a(x)=\sum_{S\ni a}x(S).
\end{equation}
The source classes are disjoint, so $\ell_a(A_m)=N_m(a)$.
The normalized Perron vector in \eqref{eq:perron} is rational: it is the unique solution of the rational linear system $(M-kI)R=0$, $\sum_aR_a=1$. Hence choose positive integers $r_a$ and $Q=\sum_ar_a$ with
\begin{equation}\label{eq:integerperron}
R_a=r_a/Q,\qquad Mr=kr.
\end{equation}
Define the polynomial entropy observable by
\begin{equation}\label{eq:L}
\Lobs(x)=\prod_{a\in\A}\ell_a(x)^{r_a}.
\end{equation}
It has integer coefficients and degree $Q$, and
\begin{equation}\label{eq:Le}
\Lobs(A_m)>0,\qquad E_m=Q^{-1}\log\Lobs(A_m).
\end{equation}

For $\mathcal{H}\subseteq\Sset$, let
\[
\mathcal F_\mathcal{H}=\{x\in[0,\infty)^{\Sset}:x(S)=0\text{ for }S\notin\mathcal{H}\},
\qquad e_\mathcal{H}(S)=\begin{cases}1,&S\in\mathcal{H},\\0,&S\notin\mathcal{H}.\end{cases}
\]
Fix an actual support cycle $\mathcal{H}_{N+j}$, $0\le j<p$, supplied by Lemma~\ref{lem:support}. Set
\begin{equation}\label{eq:lambda}
\lambda_j=
\frac{\Lobs(\Pmap(e_{\mathcal{H}_{N+j}}))}{\Lobs(e_{\mathcal{H}_{N+j}})^k}.
\end{equation}
These constants are positive rational numbers: both supports cover all letters, so both numerator and denominator are positive integers.

\begin{theorem}[Polynomial closure certificate]\label{thm:closure}
Let $\tht$ be primitive, semi-compatible and of constant length $k\ge2$. Use the source map, integer Perron weights and actual support cycle defined above. For each phase $j$, the following conditions are equivalent:
\begin{enumerate}
\item The polynomial identity
\begin{equation}\label{eq:closure}
\Lobs(\Pmap x)=\lambda_j\Lobs(x)^k
\quad\text{on }\mathcal F_{\mathcal{H}_{N+j}}
\end{equation}
holds.
\item The function
\[
x\longmapsto Q^{-1}\log\frac{\Lobs(\Pmap x)}{\Lobs(x)^k}
\]
is constant on the vectors with $x(S)>0$ for $S\in\mathcal{H}_{N+j}$ and $x(S)=0$ otherwise.
\end{enumerate}
If these conditions hold for every phase, then
\begin{equation}\label{eq:mainvalue}
s_I=k^{-N}E_N+
\frac{k^{-N-1}}{Q(1-k^{-p})}
\sum_{j=0}^{p-1}k^{-j}\log\lambda_j.
\end{equation}
Each identity is decided by finitely many rational coefficient comparisons. For $p=1$, the formula reduces to
\begin{equation}\label{eq:fixedvalue}
s_I=k^{-N}\left(E_N+\frac{\log\lambda_0}{Q(k-1)}\right).
\end{equation}
\end{theorem}
\noindent\hyperref[proof:thm:closure]{Go to proof.}\par

\begin{example}[Reading the closure certificate in the running example]\label{ex:closure-preview}\leavevmode
We use the same running substitution, with alphabet $\A=\{a,b,c,d\}$ and length $k=4$:
\begin{align*}
\tht(a)=\tht(b)&=\{abcd,abdc,bacd,cdab\},\\
\tht(c)=\tht(d)&=\{abab,abba,baab,baba\}.
\end{align*}
The matrix records the number of occurrences of each row letter in a production of the column letter:
\[
M=\begin{pmatrix}1&1&2&2\\1&1&2&2\\1&1&0&0\\1&1&0&0\end{pmatrix},\qquad
R=(1/3,1/3,1/6,1/6)^\top.
\]
Each production of $a,b$ has one of every letter, and each production of $c,d$ has two $a$'s and two $b$'s. Thus the substitution is semi-compatible. Since $M^2>0$, it is primitive. Direct multiplication gives $MR=4R$, and the entries of $R$ sum to one.

\smallskip\noindent\emph{1. The vector $x$ and its coordinates.}
The full source space has $2^4-1=15$ coordinates, one for each nonempty subset $S$ of $\A$. A vector $x$ assigns a nonnegative number $x(S)$ to each such subset. Write $u=x(U)$ and $v=x(V)$ for $U=\{a,b\}$ and $V=\{c,d\}$. In this example all other coordinates are set to zero. The letters $u,v$ here denote variable coordinates; the actual level counts are their specific values $u_m,v_m$.

\smallskip\noindent\emph{2. The support cycle and its face.}
At level one the two groups of productions are disjoint, giving $A_1(U)=A_1(V)=4$ and
\[
\mathcal{H}_1=\{U,V\},\qquad\mathcal{H}_m=\mathcal{H}_1\quad(m\ge1).
\]
Thus the preperiod is $N=1$ and the period is $p=1$; there is only phase $j=0$. The symbol $N$ is this support starting index, whereas $N_m(a)$ denotes a word count. The corresponding face is
\[
\mathcal F_{\mathcal{H}_1}=\{x\ge0:x(S)=0\text{ whenever }S\notin\{U,V\}\}.
\]
It includes every pair $u,v\ge0$, not only the actual integer pairs $(u_m,v_m)$. Its positive part means $u>0,v>0$.

\smallskip\noindent\emph{3. Each letter observable $\ell_a$.}
At $x=A_m$, the function $\ell_a(x)=\sum_{S\ni a}x(S)$ counts the distinct words generated from $a$. On this face the only source containing $a$ or $b$ is $U$, and the only one containing $c$ or $d$ is $V$. Therefore
\[
\ell_a(x)=\ell_b(x)=u,\qquad
\ell_c(x)=\ell_d(x)=v.
\]
In particular, at $x=A_m$ these are exactly $N_m(a),N_m(b),N_m(c),N_m(d)$.

\smallskip\noindent\emph{4. Integer Perron weights and the polynomial $\Lobs$.}
Clear the denominators of $R$ by taking
\[
r=(2,2,1,1)^\top,\qquad Q=\sum_ar_a=6,\qquad R_a=r_a/Q.
\]
Indeed $Mr=(8,8,4,4)^\top=4r$. The exponents in the observable come from these integer weights, not the number of productions:
\[
\Lobs(x)=\ell_a(x)^2\ell_b(x)^2\ell_c(x)\ell_d(x)
=u^2u^2vv=u^4v^2.
\]
Accordingly $Q^{-1}\log\Lobs(A_m)=\tfrac23\log u_m+\tfrac13\log v_m=E_m$.

\smallskip\noindent\emph{5. The map $\Pmap$ and the coefficient $\lambda_0$.}
The three admissible ordered patterns $UUVV,VVUU,UUUU$ produce sources $U,U,V$, respectively. Each pattern contributes its product of four coordinate counts once. The two different patterns producing $U$ add, so
\[
\Pmap_U(x)=2u^2v^2,\qquad \Pmap_V(x)=u^4;
\]
all other output coordinates vanish. The reference vector $e_{\mathcal H_1}$ has $x(U)=x(V)=1$ and all other coordinates zero. It is a test vector, not the actual count vector $A_1$, whose two coordinates are four. Thus
\[
\Lobs(e_{\mathcal{H}_1})=1,\qquad \Pmap(e_{\mathcal{H}_1})=(2,1),\qquad
\lambda_0=\frac{\Lobs(\Pmap(e_{\mathcal{H}_1}))}{\Lobs(e_{\mathcal{H}_1})^4}
=\frac{2^4\cdot1^2}{1^4}=16.
\]
Here $(2,1)$ lists only the $U,V$ coordinates. Evaluating this ratio at one vector selects a candidate multiplier; it does not yet prove closure.

\smallskip\noindent\emph{6. Verify the identity on the whole face.}
For arbitrary $u,v\ge0$, substitute the two output coordinates into $\Lobs$:
\[
\Lobs(\Pmap(x))=(2u^2v^2)^4(u^4)^2
=16u^{16}v^8=16(u^4v^2)^4=\lambda_0\Lobs(x)^k.
\]
This is a polynomial identity, including boundary values. On the positive part its logarithmic correction is $Q^{-1}\log16=2\log2/3$, agreeing with $\beta_m$ in the preceding example. We have verified the theorem's hypothesis on an entire face, rather than on a few observed levels.

\smallskip\noindent\emph{7. Substitute every parameter into the entropy formula.}
The actual initial vector is $A_N=A_1=(4,4)$ on this face, so
\[
E_N=Q^{-1}\log\Lobs(A_1)
=\tfrac16\log(4^4\cdot4^2)=2\log2.
\]
Using $k=4$, $N=1$, $p=1$, $Q=6$ and $\lambda_0=16$, the theorem gives
\begin{align*}
s_I&=4^{-1}\left(E_1+\frac{\log\lambda_0}{Q(4-1)}\right)\\
&=\frac14\left(2\log2+\frac{4\log2}{18}\right)
=\frac59\log2.
\end{align*}
The first term uses actual level-one counts; the second is the closed correction from all later levels. No periodicity of the ratio $u_m/v_m$ is required. Its nonrepetition is checked separately in Example~\ref{ex:unequal}.
\end{example}

\begin{remark}\label{rem:sufficient}
The certificate tests an entire support face. It is stronger than constancy of the correction along one particular orbit. Failure of a coefficient comparison does not prove that the actual correction sequence is nonperiodic, nor that entropy lacks another exact evaluation. The theorem is a finite sufficient certificate, not a classification of all exactly solvable substitutions.
\end{remark}

\subsection{Uniform covering and the two set conditions}
For $a\in\A$ and $\mathbf T\in\Sset^k$, define the one-step covering multiplicity
\begin{equation}\label{eq:nu}
\nu_a(\mathbf T)=\#\{u\in\tht(a):u_i\in T_i\text{ for every }i\}.
\end{equation}
It counts first-step productions, not complete production histories.

\begin{theorem}[Uniform covering certificate]\label{thm:cover}
Under the hypotheses of Theorem~\ref{thm:closure}, suppose that for each phase $j$ and letter $a$ there is an integer $c_{a,j}\in\{1,\ldots,K_a\}$ with
\begin{equation}\label{eq:covercond}
\nu_a(\mathbf T)\in\{0,c_{a,j}\}
\quad\text{for every }\mathbf T\in \mathcal H_{N+j}^k.
\end{equation}
Then all the polynomial closure identities hold, with
\[
\lambda_j=\prod_a(K_a/c_{a,j})^{r_a}.
\]
Consequently,
\begin{equation}\label{eq:covervalue}
s_I=k^{-N}E_N+
\frac{k^{-N-1}}{1-k^{-p}}
\sum_{j=0}^{p-1}k^{-j}\sum_aR_a\log(K_a/c_{a,j}).
\end{equation}
The condition is checked using only finitely many ordered type tuples and productions.
\end{theorem}
\noindent\hyperref[proof:thm:cover]{Go to proof.}\par

\begin{example}[Reading the uniform covering certificate]\leavevmode

\smallskip\noindent\emph{1. Model, support and first-level data.}
On $\A=\{a,b,c,d\}$, take $k=4$ and
\begin{align*}
\tht(a)=\tht(b)&=\{abcd,abdc,bacd,badc,cdab,cdba,dcab,dcba\},\\
\tht(c)=\tht(d)&=\{abab,abba,baab,baba\}.
\end{align*}
Each production of $a,b$ has one of every letter, and each production of $c,d$ has two $a$'s and two $b$'s. Thus the substitution is semi-compatible. Its matrix and normalized Perron vector are
\[
M=\begin{pmatrix}1&1&2&2\\1&1&2&2\\1&1&0&0\\1&1&0&0\end{pmatrix},\qquad
R=(1/3,1/3,1/6,1/6)^\top.
\]
One checks $M^2>0$ and $MR=4R$, verifying primitivity and the weights.
Write $U=\{a,b\}$, $V=\{c,d\}$, $u=x(U)$ and $v=x(V)$ for the two active coordinates. The support is $\mathcal{H}_1=\{U,V\}$ and remains fixed, so $N=p=1$ and $j=0$. The actual first-level counts are $u_1=8,v_1=4$. The numbers of productions, indexed by parent letters, are $(K_a,K_b,K_c,K_d)=(8,8,4,4)$.

\smallskip\noindent\emph{2. Count the eligible productions at each ordered tuple.}
For $UUVV$, the eligible productions of parent $a$ or $b$ are $abcd,abdc,bacd,badc$; hence $\nu_a(UUVV)=\nu_b(UUVV)=4$. For $VVUU$, they are $cdab,cdba,dcab,dcba$, again giving four. These tuples have zero multiplicity for parents $c,d$. For $UUUU$, all four productions of $c$ or $d$ are eligible, whereas none of those of $a,b$ are. Every other tuple has zero multiplicity for every parent. Thus, for each parent, all nonzero values of $\nu$ are four. The notation $c_{a,0}=4$ means the common covering multiplicity of parent $a$ in phase zero; it is distinct from the letter named $c$.

\smallskip\noindent\emph{3. Compute the observable multiplier and correction.}
The three parent sources are $U,U,V$, so $\Pmap(u,v)=(2u^2v^2,u^4)$. Integer weights $r=(2,2,1,1)$ have sum $Q=6$ and satisfy $Mr=4r$. Hence $\Lobs(u,v)=u^4v^2$. The theorem predicts
\[
\lambda_0=\prod_\alpha(K_\alpha/c_{\alpha,0})^{r_\alpha}
=(8/4)^2(8/4)^2(4/4)(4/4)=16.
\]
The index $\alpha$ runs over the four parent letters. Dividing its logarithm by $Q$ gives $(1/6)\log16=(2/3)\log2$, which also equals $\sum_\alpha R_\alpha\log(K_\alpha/c_{\alpha,0})$. This is the averaged correction; the factor four in $\nu$ is not a coefficient to multiply into $\Pmap$.

\smallskip\noindent\emph{4. Use the actual initial counts in the entropy formula.}
Here
\[
E_1=\tfrac23\log8+\tfrac13\log4=\tfrac83\log2.
\]
With $k=4$, $N=p=1$, the covering formula becomes
\[
s_I=\tfrac14 E_1+\tfrac{1}{4(4-1)}\,\tfrac23\log2
=\tfrac23\log2+\tfrac1{18}\log2=\tfrac{13}{18}\log2.
\]
For parents $a,b$ the covering multiplicity lies strictly between one and the number of productions: $1<4<8$. The theorem applies to the whole two-coordinate face, including arbitrary positive values of $u,v$.
\end{example}

\begin{definition}[Identical and disjoint set conditions]\label{def two conds}
The identical set condition means
\[
\tht^m(u)=\tht^m(v)
\quad(a\in\A,\ u,v\in\tht(a),\ m\ge1).
\]
The disjoint set condition means
\[
\tht^m(u)\cap\tht^m(v)=\varnothing
\quad(a\in\A,\ u, v\in\tht(a),\ u\neq v,\ m\ge1).
\]
\end{definition}

\begin{corollary}[The two set conditions as closure certificates]\label{cor:two}
Let $\tht$ be primitive, semi-compatible and of constant length $k$. If it has the identical set condition, its actual faces $\mathcal F_{\mathcal{H}_m}$ satisfy $\Lobs\circ\Pmap=\Lobs^k$ for all $m\ge1$, and
\[
s_I=\frac{E_1}{k}.
\]
If it has the disjoint set condition, these faces satisfy
\[
\Lobs\circ\Pmap=\left(\prod_aK_a^{r_a}\right)\Lobs^k,
\qquad s_I=\frac{E_1}{k-1}.
\]
In both cases these values equal $h_{\rm top}(X_\tht)$.
\end{corollary}
\noindent\hyperref[proof:cor:two]{Go to proof.}\par

\begin{example}[Reading the identical and disjoint special cases]\label{ex:two}\leavevmode

\smallskip\noindent\emph{1. Identical descendants: production choices have the same output set.}
Take $\tht(a)=\tht(b)=\{ab,ba\}$, of length $k=2$. The substitution is semi-compatible, and its substitution matrix is the positive all-one $2\times2$ matrix which has $R=(1/2,1/2)^\top$. The sets $\tht^m(a)$ and $\tht^m(b)$ are equal for every $m\ge1$. Consequently $\tht^m(ab)$ and $\tht^m(ba)$ are both the concatenation of this same set with itself. This verifies the identical set condition, rather than just equality of their cardinalities.

At every level $m\ge1$ the sole source type is $V=\{a,b\}$. Write $t=x(V)$ for its coordinate; $t$ is a number of words when $x=A_m$. The sole ordered tuple is $(V,V)$, and both productions of each parent are eligible. Thus $K_a=K_b=2$ and $c_{a,0}=c_{b,0}=2$. Its parent source is $V$, and the coordinate map is $\Pmap_V(t)=t^2$. The same block pair can be generated by either production, but remains one output word.

Integer weights $r=(1,1)$ and $Q=2$ give $\ell_a=\ell_b=t$ and $\Lobs=t^2$. Therefore $\Lobs(\Pmap(t))=t^4=\Lobs(t)^2$, with $\lambda_0=1$. The actual first-level coordinate is $t_1=2$, so $E_1=Q^{-1}\log(t_1^2)=\log2$. The support parameters are $N=p=1$. Substitution in Theorem~\ref{thm:closure} gives
\[
s_I=\tfrac12\left(E_1+\frac{\log1}{2(2-1)}\right)
=\tfrac12\log2=E_1/k.
\]

\smallskip\noindent\emph{2. Disjoint descendants: different ordered patterns remain different.}
For random period doubling take $\tht(a)=\{ab,ba\}$ and $\tht(b)=\{aa\}$, again of length two. Here
\[
M=\begin{pmatrix}1&2\\1&0\end{pmatrix},\quad
M^2=\begin{pmatrix}3&2\\1&2\end{pmatrix}>0,\quad
R=(2/3,1/3)^\top.
\]
The level-one outputs of $a$ and $b$ are disjoint. If their level-$m$ outputs are disjoint, any two different length-two productions have a position with different letters, and their length-$2^m$ blocks at that position have disjoint possible outputs. This proves disjointness at the next level, and also proves the disjoint set condition for distinct productions of one parent.

The types are $U_a=\{a\}$ and $U_b=\{b\}$. Let $x,y$ denote the variable coordinates indexed by $U_a,U_b$, respectively, so $(x,y)$ is the two-coordinate vector. Tuples $U_aU_b,U_bU_a$ produce parent type $U_a$; $U_aU_a$ produces $U_b$; $U_bU_b$ is inadmissible. Every admissible tuple has one eligible production of its parent, giving $c_{a,0}=c_{b,0}=1$ and
\[
\Pmap(x,y)=(2xy,x^2),\qquad r=(2,1),\quad Q=3,\quad\Lobs=x^2y.
\]
Hence $\Lobs(\Pmap(x,y))=(2xy)^2x^2=4\Lobs(x,y)^2$, with multiplier $\lambda_0=K_a^2K_b=2^2\cdot1=4$. The singleton support is fixed even at level zero, where $(x_0,y_0)=(1,1)$ and $E_0=0$. Applying the main theorem with $N=0,p=1$ gives
\[
s_I=E_0+\frac{\log4}{3(2-1)}=\tfrac23\log2.
\]
Alternatively $E_1=(2/3)\log2+(1/3)\log1$, so the same value is $E_1/(k-1)$. Both special cases have thus been put in source coordinates, their face identities checked, and their values obtained from the main theorem.
\end{example}

\subsection{Periodic normalized counts as a separate certificate}

The preceding results evaluate the Perron-weighted logarithmic count $E_m$ through the observable $\Lobs$. We now separate the total size and the source proportions of the same count vector $A_m$. This gives another sufficient certificate, based on an exact return of the proportions rather than on polynomial closure. The source types and the map $\Pmap$ remain unchanged.

\begin{itemize}
\item $\Sset=2^{\A}\setminus\{\varnothing\}$ indexes the possible source sets. The integer $A_m(S)$ counts the distinct level-$m$ words whose possible initial letters are exactly $S$, and $A_m=(A_m(S))_{S\in\Sset}$ is the vector of these counts.
\item $\mathcal B_m=\bigcup_{a\in\A}\tht^m(a)$ is the output union, whereas $B_m=\#\mathcal B_m\ge1$ is a number, with $B_m=\sum_{S\in\Sset}A_m(S)$. The source classes partition this union, so no word is counted twice in $B_m$.
\item Define the normalized source vector coordinate by coordinate:
\[
z_m(S)=\frac{A_m(S)}{B_m}\quad(S\in\Sset),\qquad
z_m=(z_m(S))_{S\in\Sset}.
\]
Thus $A_m=B_m z_m$ and $\sum_S z_m(S)=1$. The notation $A_m/B_m$ means division of every coordinate by the same scalar. If one chooses a distinct word uniformly from $\mathcal B_m$, then $z_m(S)$ is the probability that its source set is $S$. These source proportions are not production probabilities or the letter-indexed Perron weights $R_a$.
\item For a general source-proportion vector in
\[
\Delta_{\Sset}=\{z\in[0,\infty)^{\Sset}:\sum_S z(S)=1\},
\]
define
\[
C(z)=\sum_{S\in\Sset}\Pmap_S(z),\qquad
G(z)(S)=\frac{\Pmap_S(z)}{C(z)}\quad(C(z)>0).
\]
The scalar $C(z)$ is the total mass after applying the counting polynomial, and $G(z)\in\Delta_{\Sset}$ is its normalized vector. The map $G$ is defined only where $C(z)>0$.
\end{itemize}

Homogeneity of degree $k$ gives $\Pmap(B_mz_m)=B_m^k\Pmap(z_m)$. Summing its coordinates and then dividing by their sum yields
\begin{equation}\label{eq:radial}
B_{m+1}=B_m^kC(z_m),\qquad z_{m+1}=G(z_m).
\end{equation}
The first equation updates the number of distinct words; the second updates their source proportions. For $z\in\Delta_{\Sset}$, $0\le C(z)\le1$: its terms correspond to admissible ordered source tuples, whereas the sum over all tuples is $(\sum_Sz(S))^k=1$. Along the actual count orbit, $C(z_m)=B_{m+1}/B_m^k>0$. Taking logarithms of the first equation gives the scalar correction
\[
\log B_{m+1}=k\log B_m+\log C(z_m).
\]
This parallels $E_{m+1}=kE_m+\beta_m$ from Lemma~\ref{lem:correction}, but uses a different count: $\log C(z_m)\le0$ corrects the total union count, whereas $\beta_m\ge0$ corrects the Perron-weighted letter counts. The two normalized limits agree under the primitive semi-compatible assumptions; the finite-level corrections need not agree.

In the running example, only $U=\{a,b\}$ and $V=\{c,d\}$ occur from level one. Its counts give
\[
\begin{aligned}
B_1&=4+4=8,& (z_1(U),z_1(V))&=(1/2,1/2),\\
B_2&=512+256=768,& (z_2(U),z_2(V))&=(2/3,1/3).
\end{aligned}
\]
All other coordinates are zero. On this face the same recurrence gives $C(z)=2z(U)^2z(V)^2+z(U)^4$, so $C(z_1)=3/16$ and $B_1^4C(z_1)=8^4(3/16)=768$. Normalizing the two output coordinates gives $G(z_1)=(2/3,1/3)$. Thus a fixed support does not mean fixed proportions.

For the next proposition, $N\ge0$ and $p\ge1$ specify a proposed return of $z_m$. They are chosen anew for this test, not inherited from the support cycle of Theorem~\ref{thm:closure}. A support return alone does not meet its hypothesis.

\begin{proposition}[Exact return certificate]\label{prop:return}
For a constant-length substitution and specified $N\ge0,p\ge1$, $z_{N+p}=z_N$ holds if and only if
\begin{equation}\label{eq:cross}
A_{N+p}(S)A_N(T)=A_{N+p}(T)A_N(S)
\quad(S,T\in\Sset).
\end{equation}
If it holds, the entire subsequent normalized orbit is periodic and its union-count entropy $s_{\rm cnt}=\lim_m k^{-m}\log B_m$ is
\begin{equation}\label{eq:returnvalue}
s_{\rm cnt}=k^{-N}\log B_N+
\frac{k^{-N-1}}{1-k^{-p}}
\sum_{j=0}^{p-1}k^{-j}\log C(z_{N+j}).
\end{equation}
For primitive semi-compatible substitutions this equals $s_I$. For fixed $(N,p)$ the certificate is checked by finitely many integer computations.
\end{proposition}
\noindent\hyperref[proof:prop:return]{Go to proof.}\par

\begin{example}[Reading an exact normalized return]\leavevmode

\smallskip\noindent\emph{1. A fixed normalized state after one transient step.}
For $\tht(a)=\tht(b)=\{ab,ba\}$, $k=2$ and the positive all-one matrix verify the primitive semi-compatible assumptions. At level one the only type is $V=\{a,b\}$, its count is $A_1(V)=2$, and the union count is $B_1=2$. The normalized vector $z_1=A_1/B_1$ therefore has $z_1(V)=1$ and all other coordinates zero. Since $\Pmap_V(t)=t^2$, the radial factor is $C(z_1)=1$ and $G(z_1)=z_1$. This is a return with $N=1,p=1$; the zero-level support has two singleton types instead. The return formula gives
\[
s_I=2^{-1}\log B_1+\frac{2^{-2}}{1-2^{-1}}\log C(z_1)
=\tfrac12\log2.
\]
Here $B_1$ is a word count, $z_1$ is a normalized vector, and $C(z_1)$ is a scalar factor, not another word count.

\smallskip\noindent\emph{2. A two-cycle and its exact cross-product certificate.}
For $\tht(a)=\{ab,ba\}$ and $\tht(b)=\{aa\}$ the matrix is $\left(\begin{smallmatrix}1&2\\1&0\end{smallmatrix}\right)$, its square is positive, and $R=(2/3,1/3)^\top$. The preceding disjoint-block argument verifies singleton types $U_a,U_b$ at every level. With $A_m=(x_m,y_m)$ on these coordinates, the recurrence is $(x_{m+1},y_{m+1})=(2x_my_m,x_m^2)$. It gives
\[
A_0=(1,1),\quad A_1=(2,1),\quad A_2=(4,4).
\]
Both normalized coordinates of $A_2$ equal those of $A_0$. The nontrivial cross-product comparison is $4\cdot1=4\cdot1$; all comparisons involving other, zero coordinates also hold. Thus $N=0,p=2$ is an exact return certificate. This is not period one, since $z_1\ne z_0$.

\smallskip\noindent\emph{3. Compute the two radial factors before summing.}
For a normalized pair $z=(\xi,\eta)$, one has $C(z)=2\xi\eta+\xi^2$ and $G(z)=(2\xi\eta,\xi^2)/C(z)$. Hence
\begin{align*}
z_0&=(1/2,1/2),& C(z_0)&=1/2+1/4=3/4,\\
z_1&=(2/3,1/3),& C(z_1)&=4/9+4/9=8/9,\\
G(z_1)&=(1/2,1/2)=z_0.
\end{align*}
The symbols $\xi,\eta$ are normalized proportions, distinct from the integer counts $x_m,y_m$. The correction factors are positive, so their logarithms are defined. Now $B_0=2$, $k=2$ and the two phase indices are $j=0,1$. Substitution gives
\[
s_I=\log2+\frac{1/2}{1-1/4}
\bigl(\log(3/4)+\tfrac12\log(8/9)\bigr)=\tfrac23\log2.
\]
The coefficient of the second logarithm is $k^{-1}=1/2$, reflecting its later phase. The negative logarithms of $C$ reduce the normalized union count to its limiting entropy.
\end{example}

\begin{remark}
Enumerating pairs $(N,p)$ finds a certificate if an exact return exists. The proposition does not assert that such an enumeration terminates when no return exists. Convergence of normalized counts is not an exact-return certificate.
\end{remark}

\subsection{A procedure that always terminates}
The finite procedure concerns polynomial closure on the actual support cycle. A negative answer means failure of this certificate, not failure of every possible exact entropy method.
\begin{theorem}[Finite termination of the closure test]\label{thm:termination}
Given the finite production sets of a primitive semi-compatible constant-length substitution on $n$ letters, the following exact procedure always terminates.
\begin{enumerate}
\item List $\Sset$ and all ordered tuples in $\Sset^k$; compute their parent sources $F$ and thereby the integer polynomial map $\Pmap$.
\item Start with the support of all singleton types, $\mathcal{H}_0=\{\{a\}:a\in\mathcal{A}\}$, and apply $\Gamma$ until the first repeated state. Record its preperiod $N$ and period $p$.
\item Solve $(M-kI)r=0$ over the rationals, choose positive integer weights, and form $\Lobs$. Compute $A_N$ by $N$ applications of $\Pmap$.
\item For each phase compute $\lambda_j$ by \eqref{eq:lambda}, and compare the coefficients of $\Lobs\circ\Pmap$ and $\lambda_j\Lobs^k$ after setting all variables outside $\mathcal{H}_{N+j}$ equal to zero.
\end{enumerate}
Put $D=2^n-1$ and $J=2^D-1$. At most $D^k$ tuple evaluations construct $\Pmap$, and at most $J$ support updates find the cycle. For a phase with $h$ active coordinates, at most
\[
\binom{kQ+h-1}{h-1}
\]
coefficients of the degree-$kQ$ difference need to be compared. All computations use finite sets, integers and rational numbers.

The procedure returns either the formula \eqref{eq:mainvalue}, if every comparison succeeds, or a phase and a nonzero coefficient witnessing failure of its polynomial identity. The test succeeds if and only if the correction observable is constant on the positive part of every face in the detected cycle. In particular it succeeds under the uniform covering condition, and for both the identical and disjoint set conditions.
\end{theorem}
\noindent\hyperref[proof:thm:termination]{Go to proof.}\par

\begin{example}[Reading each step of finite termination]\leavevmode

\smallskip\noindent\emph{1. Finite input and the full versus active type spaces.}
On $\A=\{a,b,c,d\}$, take $k=4$ and
\begin{align*}
\tht(a)=\tht(b)&=\{abcd,abdc,bacd,cdab\},\\
\tht(c)=\tht(d)&=\{abab,abba,baab,baba\}.
\end{align*}
Each production of $a,b$ has one of every letter, and each production of $c,d$ has two $a$'s and two $b$'s. Thus the substitution is semi-compatible. Its matrix and normalized Perron vector are
\[
M=\begin{pmatrix}1&1&2&2\\1&1&2&2\\1&1&0&0\\1&1&0&0\end{pmatrix},\qquad
R=(1/3,1/3,1/6,1/6)^\top.
\]
One checks $M^2>0$ and $MR=4R$, verifying primitivity and the weights.
Here $n=4$, $k=4$ and $D=2^n-1=15$ possible source types. The full construction examines $D^k=15^4=50625$ ordered tuples, each checked against the finite production sets. The bound $J=2^D-1=32767$ counts possible nonempty supports; the symbol $J$ is reserved for this finite-state bound, while $B_m$ always denotes the output-union count.

\smallskip\noindent\emph{2. Stop the support iteration at its first repeat.}
At level zero $\mathcal{H}_0$ consists of the four singleton types. The first update gives $\mathcal{H}_1=\{U,V\}$, where $U=\{a,b\}$ and $V=\{c,d\}$. Of the sixteen tuples in $\mathcal{H}_1^4$, only $UUVV,VVUU,UUUU$ are admissible, with outputs $U,U,V$. Thus $\mathcal{H}_2=\mathcal{H}_1$: two support updates detect $N=p=1$. The actual level-one vector is $(u_1,v_1)=(4,4)$, while the test vector $e_{\mathcal{H}_1}$ has coordinates $(1,1)$.

\smallskip\noindent\emph{3. Reduce the test to finitely many coefficients.}
Solve $Mr=4r$ to obtain $r=(2,2,1,1)$, with $Q=6$. On the face with active coordinates $u=x(U)$, $v=x(V)$, $\Pmap(u,v)=(2u^2v^2,u^4)$ and $\Lobs=u^4v^2$. Evaluating at $e_{\mathcal H_1}$ selects $\lambda_0=16$. Closure still requires comparing polynomials:
\[
\Lobs\circ\Pmap=16u^{16}v^8,\qquad
\lambda_0\Lobs^4=16u^{16}v^8.
\]
The active dimension is $h=2$ and the degree is $kQ=24$. The possible monomials are $u^i v^{24-i}$ for $i=0,\ldots,24$, explaining the bound $\binom{kQ+h-1}{h-1}=25$. The coefficient of $u^{16}v^8$ cancels, and all other coefficients are zero.

\smallskip\noindent\emph{4. Interpret the successful output.}
The test has proved an identity on the whole face. With $E_1=\log\Lobs(4,4)/6=2\log2$, it returns
\[
s_I=\tfrac14\left(2\log2+\frac{\log16}{6\cdot3}\right)=\tfrac59\log2.
\]
Termination here concerns a finite algebraic certificate; it does not require the ratio $u_m/v_m$ to return to an earlier value. The actual ratio orbit is analyzed below.
\end{example}
\begin{example}[Reading a finite negative output]\leavevmode\label{ex 3.14}

\smallskip\noindent\emph{1. Model, source coordinates and the four ordered pairs.}
Take $\tht(a)=\{ab,ba\}$ and $\tht(b)=\{ab\}$, with $k=2$. Every production contains one $a$ and one $b$, so $M$ is the positive all-one matrix and $R=(1/2,1/2)^\top$. Thus both semi-compatibility and primitivity hold. At level one, $ba$ has source $U=\{a\}$ and $ab$ has source $V=\{a,b\}$. Let $x,y$ denote the variable source coordinates indexed by $U,V$, respectively; the actual pair is $(x_1,y_1)=(1,1)$.

The pair $UU$ is inadmissible. The pair $UV$ has parent source $V$, because both parents produce $ab$. The pair $VU$ has source $U$, since only parent $a$ produces $ba$. The pair $VV$ has source $V$ and contributes once. Hence the support remains $\{U,V\}$ and
\[
\Pmap(x,y)=(xy,xy+y^2),\qquad N=p=1.
\]

\smallskip\noindent\emph{2. Construct the candidate multiplier, not yet a certificate.}
The letter observables are $\ell_a=x+y$ and $\ell_b=y$: words with source $U$ are also counted for $a$, but not for $b$. With $r=(1,1)$ and $Q=2$, the polynomial is $\Lobs=(x+y)y$. On $\mathcal{H}=\mathcal{H}_1=\{U,V\}$, the reference vector $e_\mathcal{H}=(1,1)$ gives $\Lobs(e_\mathcal{H})=2$, $\Pmap(e_\mathcal{H})=(1,2)$, and $\Lobs(\Pmap(e_\mathcal{H}))=3\cdot2=6$. Thus the candidate is $\lambda_0=6/2^2=3/2$.

\smallskip\noindent\emph{3. A nonzero coefficient witnesses failure.}
Expand both sides before comparing:
\begin{align*}
\Lobs(\Pmap(x,y))&=(2xy+y^2)(xy+y^2)
=2x^2y^2+3xy^3+y^4,\\
\lambda_0\Lobs(x,y)^2&=\tfrac32(x+y)^2y^2
=\tfrac32x^2y^2+3xy^3+\tfrac32y^4.
\end{align*}
Their difference is $\tfrac12x^2y^2-\tfrac12y^4$. Its degree-four coefficient at $x^2y^2$ is $1/2\ne0$, so the test terminates with a negative output. Notice that the difference vanishes at $(1,1)$, but equals $-6$ at $(1,2)$, the actual level-two pair. Equality at the reference vector was used only to choose $\lambda_0$, not to verify constancy.

\smallskip\noindent\emph{4. What failure says about entropy.}
This proves failure of the polynomial identity on the positive support face. It does not prove that entropy is uncomputable or that no orbit-specific solution exists. The exact source recurrence above instead gives $x_m/y_m=1/m$, leading to the explicit series and error estimate in Section~\ref{sec:binary}.
\end{example}

\section{Proofs of the general results}\label{sec:proofs}

The statements and their examples precede this section. Each proof treats the full stated hypotheses; the running example illustrates the construction but does not replace the general argument.

\subsection{Proof of Theorem~\ref{thm:source}}
\phantomsection\label{proof:thm:source}
\begin{proof}[Proof of Theorem~\ref{thm:source}]
\emph{Step 1: divide a word, not its history.} Fix $m\ge0$. Any $w\in\tht^{m+1}(a)$ has the form $w_1\cdots w_k$, with $w_i\in\tht^m(u_i)$ for some $u=u_1\cdots u_k\in\tht(a)$. Conversely such a choice yields a word in $\tht^{m+1}(a)$. Since all $w_i$ have length $k^m$, the division of $w$ at these positions is unique, independently of the production used. For a fixed divided word, membership in $\tht^{m+1}(a)$ is equivalent to the existence of a production $u\in\tht(a)$ with $u_i\in\sigma_m(w_i)$ for every $i$. This proves \eqref{eq:sourceidentity}.

\emph{Step 2: count block choices.} Fix an ordered tuple $\mathbf T$. The number of choices of divided words with $\sigma_m(w_i)=T_i$ is $\prod_i A_m(T_i)$. Concatenation of these equal-length subwords is injective, so this is also the number of different concatenated words. If $F(\mathbf T)$ is nonempty, each such word belongs to $\mathcal B_{m+1}$ and has that source set.

\emph{Step 3: exclude double counting.} Different tuples cannot count the same word, because its division and all subword source sets are unique. Summing over tuples with $F(\mathbf T)=S$ proves \eqref{eq:count}. At level zero each one-letter word has its singleton source, giving the initial vector. Formula \eqref{eq:P} proves nonnegativity, integrality and degree-$k$ homogeneity.
\end{proof}
\noindent\hyperref[thm:source]{Return to the theorem.}\par

\subsection{Proof of Lemma~\ref{lem:support}}
\phantomsection\label{proof:lem:support}
\begin{proof}[Proof of Lemma~\ref{lem:support}]
\emph{Step 1: distinguish a source type from a support.}
Recall that $\Sset=2^{\A}\setminus\{\varnothing\}$ is the set of nonempty letter subsets. An element $S\in\Sset$ is one possible source type, whereas $\mathcal{H}_m=\{S\in\Sset:A_m(S)>0\}$ is a collection of source types. Thus $S\subseteq\A$ but $\mathcal{H}_m\subseteq\Sset$. Since $\#\A=n$, there are $D=2^n-1$ possible source types. We will prove that the sequence of supports, rather than the sequence of count vectors, is a deterministic iteration on a finite collection of states. No primitivity or semi-compatibility assumption is needed for this lemma; the nonempty constant-length substitution setting of Theorem~\ref{thm:source} suffices.

\emph{Step 2: prove the support update in both directions.}
Fix $m\ge0$ and a nonempty source type $S$. Theorem~\ref{thm:source} gives
\[
A_{m+1}(S)=\sum_{\substack{(T_1,\ldots,T_k)\in\Sset^k\\F(T_1,\ldots,T_k)=S}}
\prod_{i=1}^k A_m(T_i).
\]
This is a finite sum of nonnegative integers. If $A_{m+1}(S)>0$, at least one summand is positive. A product of nonnegative numbers is positive exactly when every factor is positive, so this tuple satisfies $T_i\in\mathcal{H}_m$ for every $i$, as well as $F(T_1,\ldots,T_k)=S$. Therefore $S\in\Gamma(\mathcal{H}_m)$.
Conversely, if $S\in\Gamma(\mathcal{H}_m)$, there is a tuple in $\mathcal{H}_m^k$ with $F(T_1,\ldots,T_k)=S$. Each of its factors $A_m(T_i)$ is a positive integer, so that summand is positive and $A_{m+1}(S)>0$. Consequently
\[
S\in\mathcal{H}_{m+1}\quad\Longleftrightarrow\quad S\in\Gamma(\mathcal{H}_m),
\qquad\mathcal{H}_{m+1}=\Gamma(\mathcal{H}_m).
\]
Tuples for which $F$ is empty do not contribute to any nonempty source coordinate. Nonnegativity is essential here: there can be no cancellation between contributing terms.

\emph{Step 3: show that every support is nonempty and covers every letter.}
First, $\tht^m(a)$ is nonempty for every $m\ge0$ and every letter $a$. This follows by induction: $\tht^0(a)=\{a\}$; if all level-$m$ sets are nonempty, choose $u\in\tht(a)$ and one word from each $\tht^m(u_i)$. Their concatenation belongs to $\tht^{m+1}(a)$.
Now fix $m$ and $a$. Choose $w\in\tht^m(a)$ and let
\[
S_w=\sigma_m(w)=\{b\in\A:w\in\tht^m(b)\}.
\]
Then $a\in S_w$, and the word $w$ is counted in $A_m(S_w)$, so $A_m(S_w)\ge1$ and $S_w\in\mathcal{H}_m$. As this holds for each $a$, while every source type is a subset of $\A$, we obtain both inclusions in
\[
\bigcup_{S\in\mathcal{H}_m}S=\A.
\]
In particular $\mathcal{H}_m\ne\varnothing$. At level zero the support is exactly $\mathcal{H}_0=\{\{a\}:a\in\A\}$.
For completeness, the update also preserves the covering property directly. If $\mathcal{H}$ covers $\A$, fix a parent $a$ and choose $u\in\tht(a)$. For each position choose $T_i\in \mathcal{H}$ containing $u_i$. Then $a\in F(T_1,\ldots,T_k)$, so this nonempty output type belongs to $\Gamma(\mathcal{H})$. Thus $\Gamma(\mathcal{H})$ covers every parent. We only iterate on covering supports; an arbitrary nonempty collection that does not cover the alphabet need not have a nonempty successor.

\emph{Step 4: locate a repeated support with an explicit bound.}
A support is a nonempty subset of the $D$-element set $\Sset$. There are
\[
J=\sum_{h=1}^D\binom{D}{h}=2^D-1
\]
such subsets. The covering property may reduce the number of reachable states, but this larger bound suffices. The list $\mathcal{H}_0,\mathcal{H}_1,\ldots,\mathcal{H}_J$ contains $J+1$ supports, all in a collection of at most $J$ states. Hence two of them coincide.
More precisely, let $\tau\ge1$ be the smallest index such that $\mathcal{H}_\tau$ equals an earlier support. The preceding argument proves $\tau\le J$. By minimality of $\tau$, the supports $\mathcal{H}_0,\ldots,\mathcal{H}_{\tau-1}$ are pairwise distinct. There is therefore a unique index $N$ with $0\le N<\tau$ and $\mathcal{H}_\tau=\mathcal{H}_N$. Define $p=\tau-N$. Then
\[
N\ge0,\qquad p\ge1,\qquad N+p=\tau\le2^D-1,
\qquad\mathcal{H}_{N+p}=\mathcal{H}_N.
\]
Here $N$ is the starting level of the eventual cycle and $p$ is its length, not a count of words or productions.

\emph{Step 5: propagate the equality to all later levels.}
The update $\Gamma$ depends only on the support supplied to it and the fixed substitution, not on the level or on the positive values of the counts. We prove by induction on $d\ge0$ that
\[
\mathcal{H}_{N+p+d}=\mathcal{H}_{N+d}.
\]
For $d=0$ this is the equality from Step 4. If it holds for $d$, applying the same map to both sides gives
\[
\mathcal{H}_{N+p+d+1}=\Gamma(\mathcal{H}_{N+p+d})
=\Gamma(\mathcal{H}_{N+d})=\mathcal{H}_{N+d+1}.
\]
This proves the induction. Fix $0\le j<p$. Starting with $\mathcal{H}_{N+p+j}=\mathcal{H}_{N+j}$ and repeatedly using the same equality gives, by induction on $t\ge0$,
\[
\mathcal{H}_{N+tp+j}=\mathcal{H}_{N+j}.
\]
Thus every phase of the cycle repeats forever. This conclusion concerns which source coordinates are positive; it does not assert that their values, or their normalized proportions, repeat.

\emph{Step 6: describe the finite exact procedure.}
Start from the explicit singleton support $\mathcal{H}_0$ and store it. Given a stored support $\mathcal{H}$, enumerate all ordered tuples $(T_1,\ldots,T_k)\in\mathcal{H}^k$. For each tuple compute $F(T_1,\ldots,T_k)$ by examining each parent $a$ and each word $u\in\tht(a)$, and include $a$ precisely when at least one such word satisfies $u_i\in T_i$ for all $1\le i\le k$. Discard empty output sets and remove duplicates among the remaining sets. The resulting collection is exactly $\Gamma(\mathcal{H})$.
Each update is finite: there are at most $D^k$ tuples, finitely many parents and productions, and $k$ membership tests for each production. Encode letter subsets by their membership vectors and supports by collections of these vectors; equality of supports is then an exact finite set comparison. After each update, compare the new support with all previously stored supports. At the first match, its current index is $\tau$ and its stored index is $N$; return $N$ and $p=\tau-N$. Step 4 shows that at most $J=2^D-1$ updates are needed, and Step 5 proves that the returned cycle remains valid at every later level. This procedure uses only finite set operations and does not enumerate inflation words or test approximate equality of count ratios.
\end{proof}
\noindent\hyperref[lem:support]{Return to the lemma.}\par

\subsection{Proof of Lemma~\ref{lem:correction}}
\phantomsection\label{proof:lem:correction}
\begin{proof}[Proof of Lemma~\ref{lem:correction}]
\emph{Step 1: fix the objects and the matrix convention.}
Fix an integer $m\ge0$ and a parent letter $a\in\A$. The set $\tht^m(b)$ contains distinct output words, not production histories, and $N_m(b)=\#\tht^m(b)\ge1$. Every such word has length $k^m$. The matrix entry $M_{b,a}$ counts occurrences of $b$ in a production of the parent $a$: the parent indexes the column. Semi-compatibility says that this count is the same for every $u\in\tht(a)$. We use the right Perron vector $R$, so $\sum_aM_{b,a}R_a=kR_b$ for each $b$.

\emph{Step 2: count the descendants of one fixed production.}
Take $u=u_1\cdots u_k\in\tht(a)$ and define its descendant set
\[
C_m(u)=\{w_1\cdots w_k:w_i\in\tht^m(u_i),\ 1\le i\le k\}.
\]
The concatenation map from $\prod_{i=1}^k\tht^m(u_i)$ onto $C_m(u)$ is surjective by this definition. It is also injective: if two tuples have the same concatenation, its subword in positions $(i-1)k^m+1,\ldots,ik^m$ recovers their common $i$th component. Thus even when a component word has several production histories, it is counted only once. The choices at different positions form a Cartesian product, including when some $u_i$ coincide. Consequently
\[
\begin{aligned}
\#C_m(u)
&=\prod_{i=1}^k N_m(u_i)
=\prod_{b\in\A}N_m(b)^{|u|_b}\\
&=\prod_{b\in\A}N_m(b)^{M_{b,a}}
=D_{m,a}.
\end{aligned}
\]
The last equality involving the matrix uses semi-compatibility. In particular, the cardinality $D_{m,a}$ is independent of the chosen production $u$, although the sets $C_m(u)$ need not be identical or disjoint.

\emph{Step 3: bound the union, allowing arbitrary overlaps.}
Separating the first substitution step from the next $m$ steps gives the exact set identity
\[
\tht^{m+1}(a)=\bigcup_{u\in\tht(a)}C_m(u).
\]
Indeed, every output has some first production $u$ and then one descendant word at each position; conversely, all these choices are admitted by the substitution. Since $\tht(a)$ is nonempty, choose one production $u^*$. Inclusion of $C_m(u^*)$ gives the lower bound, while the union bound gives the upper bound:
\[
D_{m,a}=\#C_m(u^*)
\le N_{m+1}(a)
\le\sum_{u\in\tht(a)}\#C_m(u)
=K_aD_{m,a}.
\]
No assumption about overlaps is used. As $D_{m,a}\ge1$, division gives $1\le\gamma_{m,a}\le K_a$. Taking natural logarithms, multiplying by $R_a>0$, and summing yields
\[
0\le\beta_m=\sum_aR_a\log\gamma_{m,a}
\le\sum_aR_a\log K_a=E_1,
\]
because $N_1(a)=K_a$. This bound is uniform in $m$.

\emph{Step 4: derive the weighted logarithmic recurrence.}
By the definition of $\gamma_{m,a}$ and positivity of all counts,
\[
\log N_{m+1}(a)
=\sum_bM_{b,a}\log N_m(b)+\log\gamma_{m,a}.
\]
The alphabet is finite, so the following interchange is a finite sum, requiring no convergence argument:
\[
\begin{aligned}
E_{m+1}
&=\sum_aR_a\log N_{m+1}(a)\\
&=\sum_a\sum_bR_aM_{b,a}\log N_m(b)
  +\sum_aR_a\log\gamma_{m,a}\\
&=\sum_b\left(\sum_aM_{b,a}R_a\right)\log N_m(b)+\beta_m\\
&=\sum_b kR_b\log N_m(b)+\beta_m
=kE_m+\beta_m.
\end{aligned}
\]
The penultimate equality uses $MR=kR$, with precisely the row/column convention specified in Step 1. This proves \eqref{eq:Erec}.

\emph{Step 5: telescope at finite levels before taking a limit.}
Fix integers $q\ge0$ and $t>q$. Dividing the recurrence by $k^{m+1}$ gives
\[
k^{-m-1}E_{m+1}-k^{-m}E_m=k^{-m-1}\beta_m.
\]
Sum this identity for $m=q,\ldots,t-1$. Each intermediate term $k^{-j}E_j$, $q<j<t$, occurs once with each sign and cancels. Hence
\[
k^{-t}E_t-k^{-q}E_q
=\sum_{m=q}^{t-1}k^{-m-1}\beta_m.
\]
In particular the normalized logarithmic averages $k^{-m}E_m$ are nondecreasing. Moreover, comparison with a geometric series gives
\[
0\le\sum_{m=q}^{t-1}k^{-m-1}\beta_m
\le E_1 k^{-q-1}\frac{1-k^{-(t-q)}}{1-k^{-1}}
=\frac{E_1}{k-1}k^{-q}\bigl(1-k^{-(t-q)}\bigr).
\]
Taking $q=0$ and using $E_0=0$ also bounds all normalized counts by $E_1/(k-1)$.

\emph{Step 6: identify the limit and quantify the remaining error.}
The bounds in Step 3 and $k\ge2$ imply absolute convergence of the correction series, since
\[
\sum_{m=q}^{\infty}|k^{-m-1}\beta_m|
\le E_1\sum_{m=q}^{\infty}k^{-m-1}
=\frac{E_1}{k-1}k^{-q}<\infty.
\]
Under the primitive semi-compatible assumptions, the previously stated external result \eqref{eq:known} gives $k^{-t}\log N_t(a)\to s_I$ for every letter $a$. The alphabet is finite and $\sum_aR_a=1$, so
\[
\lim_{t\to\infty}k^{-t}E_t
=\sum_aR_a\lim_{t\to\infty}k^{-t}\log N_t(a)
=\sum_aR_as_I=s_I.
\]
Thus taking limits of both sides of the finite identity in Step 5 proves
\[
s_I=k^{-q}E_q+\sum_{m=q}^{\infty}k^{-m-1}\beta_m,
\qquad
0\le s_I-k^{-q}E_q\le\frac{E_1}{k-1}k^{-q}.
\]
There is no exchange of two infinite summations here. More generally, after summing corrections only through level $t-1$, the remaining error is exactly
\[
\begin{aligned}
s_I-\left(k^{-q}E_q+\sum_{m=q}^{t-1}k^{-m-1}\beta_m\right)
&=\sum_{m=t}^{\infty}k^{-m-1}\beta_m,\\
0\le\sum_{m=t}^{\infty}k^{-m-1}\beta_m
&\le\frac{E_1}{k-1}k^{-t}.
\end{aligned}
\]
This proves \eqref{eq:corseries} and also gives an explicit bound for every finite truncation. Primitivity is used for the common-limit identification, not for the elementary union bounds or the finite weighted recurrence.

\emph{Step 7: check the initial level and the degenerate bound.}
At $m=0$, $\tht^0(b)=\{b\}$, so $N_0(b)=1$, $D_{0,a}=1$, and $C_0(u)=\{u\}$. Distinct productions give distinct singleton sets; hence $\gamma_{0,a}=K_a$ and $\beta_0=\sum_aR_a\log K_a=E_1$. The recurrence therefore gives $E_1=kE_0+\beta_0$, and the series is valid also for $q=0$. Finally, if $E_1=0$, positivity of $R_a$ and $\log K_a\ge0$ force $K_a=1$ for every parent. The bound already proved then gives $\beta_m=0$ for all $m$, so $E_m=0$ and $s_I=0$; no division by $E_1$ is needed.
\end{proof}
\noindent\hyperref[lem:correction]{Return to the lemma.}\par

\subsection{Proof of Theorem~\ref{thm:closure}}
\phantomsection\label{proof:thm:closure}
\begin{proof}[Proof of Theorem~\ref{thm:closure}]
We first justify the integer weights. Every column of $M$ sums to $k$, so $k$ is its Perron eigenvalue. Primitivity makes this eigenvalue simple; therefore the normalized solution of \eqref{eq:perron} is unique. Gaussian elimination over the rationals yields a rational solution. Clearing its denominators gives \eqref{eq:integerperron}. The positivity of $R$ makes all $r_a$ positive. This construction does not require any assumption about the remaining eigenvalues.

For an actual support $\mathcal{H}$, every letter belongs to some element of $\mathcal{H}$. Thus all $\ell_a(x)>0$ when $x\in\mathcal{F}_\mathcal{H}$ with $x(S)>0$ for every $S\in\mathcal{H}$. Then the support of $\Pmap$ on such vectors is exactly $\Gamma(\mathcal{H})$, which also covers all letters. The logarithmic ratio in condition (2) is consequently well-defined. Evaluating it at $e_\mathcal H$ identifies its constant value, if it is constant, as $Q^{-1}\log\lambda_j$.

Condition (1) immediately implies (2). Conversely, condition (2) implies that the difference
\[
\Lobs(\Pmap x)-\lambda_j\Lobs(x)^k
\]
vanishes on the positive orthant of the coordinate space indexed by $\mathcal{H}_{N+j}$. A polynomial vanishing on a nonempty open set is identically zero. For completeness, fix all but one variable at positive values; the resulting one-variable polynomial has infinitely many roots, so its coefficients vanish. Repeating this argument in the remaining variables proves that all coefficients of the multivariable polynomial vanish. The identity therefore extends to the entire face, including its boundary.

Now apply \eqref{eq:closure} to $A_{N+tp+j}$. Equations \eqref{eq:count} and \eqref{eq:Le} give
\[
E_{m+1}=kE_m+Q^{-1}\log\lambda_j
\quad(m=N+tp+j).
\]
Equivalently, the corrections $\beta_m$ from Lemma~\ref{lem:correction} are periodic, with value $Q^{-1}\log\lambda_j$ in phase $j$. The absolutely convergent series \eqref{eq:corseries}, taken from level $N$, may thus be grouped by $m=N+tp+j$:
\begin{align*}
s_I-k^{-N}E_N
&=Q^{-1}\sum_{j=0}^{p-1}\sum_{t=0}^{\infty}
k^{-N-tp-j-1}\log\lambda_j\\
&=\frac{k^{-N-1}}{Q(1-k^{-p})}
\sum_{j=0}^{p-1}k^{-j}\log\lambda_j.
\end{align*}
This proves \eqref{eq:mainvalue}, and $p=1$ gives \eqref{eq:fixedvalue}.

Finally, restriction to the face is performed by setting every variable outside $\mathcal{H}_{N+j}$ equal to zero. Both polynomials in \eqref{eq:closure} have degree $kQ$ and rational coefficients. Expand them, clear the denominator of $\lambda_j$, and compare all coefficients. There are finitely many monomials. This decides the stated face identity exactly, without numerical approximation or orbit sampling.
\end{proof}
\noindent\hyperref[thm:closure]{Return to the theorem.}\par

\subsection{Proof of Theorem~\ref{thm:cover}}
\phantomsection\label{proof:thm:cover}
\begin{proof}[Proof of Theorem~\ref{thm:cover}]
Fix a phase and write $\mathcal{H}=\mathcal{H}_{N+j}$. For a vector supported on $\mathcal{H}$, define
\[
\mathcal D_a(x)=\prod_b\ell_b(x)^{M_{b,a}}.
\]
For a fixed production $u\in\tht(a)$, expansion of its position-wise choices gives
\[
\prod_{i=1}^k\sum_{T\in\mathcal{H}:u_i\in T}x(T)
=\prod_b\ell_b(x)^{|u|_b}=\mathcal D_a(x).
\]
Semi-compatibility makes this polynomial independent of $u$. Summing over productions, and then regrouping by type tuples, yields
\begin{align}\label{eq:weightedcover}
K_a\mathcal D_a(x)&=\sum_{u\in\tht(a)}\prod_{i=1}^k\sum_{T\in \mathcal{H}:u_i\in T}x(T)=\sum_{u\in\tht(a)}\sum_{\mathbf T\in \mathcal{H}^k}(\prod_{i=1}^k\mathbbm{1}_{\{u_i\in T_i\}})\prod_{i=1}^kx(T_i)\notag\\&=\sum_{\mathbf T\in\mathcal{H}^k}(\sum_{u\in\tht(a)}\prod_{i=1}^k\mathbbm{1}_{\{u_i\in T_i\}})\prod_{i=1}^kx(T_i)\notag\\&=\sum_{\mathbf T\in\mathcal{H}^k}\#\{u\in\tht(a):u_i\in T_i\textup{ for all }1\le i\le k\}\prod_{i=1}^k x(T_i)\notag\\&=\sum_{\mathbf T\in \mathcal{H}^k}
\nu_a(\mathbf T)\prod_{i=1}^k x(T_i).
\end{align}
On the other hand, $a\in F(\mathbf T)$ exactly when $\nu_a(\mathbf T)>0$, and hence
\[
\ell_a(\Pmap x)=\sum_{\mathbf T\in\mathcal{H}^k:\nu_a(\mathbf T)>0}
\prod_i x(T_i).
\]
Under \eqref{eq:covercond}, comparison with (\ref{eq:weightedcover}) gives the polynomial identity
\[
\ell_a(\Pmap x)=(K_a/c_{a,j})\mathcal D_a(x).
\]
Multiply these identities after raising them to their weights $r_a$. Using $Mr=kr$,
\begin{align*}
\Lobs(\Pmap x)
&=\prod_a(K_a/c_{a,j})^{r_a}
\prod_b\ell_b(x)^{\sum_aM_{b,a}r_a}\\
&=\prod_a(K_a/c_{a,j})^{r_a}\Lobs(x)^k.
\end{align*}
Theorem~\ref{thm:closure} now gives \eqref{eq:covervalue}. The finite sets $\mathcal{H}^k$ and $\tht(a)$ make the covering test finite. At least one tuple has positive multiplicity for each $a$, since $\mathcal{H}$ covers all letters and $\tht(a)$ is nonempty.
\end{proof}
\noindent\hyperref[thm:cover]{Return to the theorem.}\par

\subsection{Proof of Corollary~\ref{cor:two}}
\phantomsection\label{proof:cor:two}
\begin{proof}[Proof of Corollary~\ref{cor:two}]
Fix $m\ge1$ and a tuple in $\mathcal{H}_m^k$. Choose subwords $w_i$ realizing its source types and put $w=w_1\cdots w_k$. A production $u\in\tht(a)$ generates this divided word after $m$ further steps exactly when $u_i\in T_i$ for every $i$. Thus the number of such productions is $\nu_a(\mathbf T)$.

Under the identical condition, membership of $w$ in one production's descendant set implies membership in all $K_a$ such sets. Hence the nonzero multiplicity is $K_a$. Under the disjoint condition, it is $1$. The weighted-cover calculation in the proof of Theorem~\ref{thm:cover} gives the asserted face identities, with multipliers $1$ and $\prod_aK_a^{r_a}$ respectively. These identities hold on every actual face from level one, not merely on the eventual cycle.

Choose a support cycle beginning at $N\ge1$. Apply Theorem~\ref{thm:closure} to the face identities just proved. Its phase multipliers are all $1$ in the identical case and all $\prod_aK_a^{r_a}$ in the disjoint case. Thus its finite formula becomes $k^{-N}E_N$ or $k^{-N}(E_N+E_1/(k-1))$, respectively. The first-level data give $E_N=k^{N-1}E_1$ or $E_N=k^{N-1}E_1+E_1(k^{N-1}-1)/(k-1)$, by induction on the scalar recurrence. Substitution yields exactly $E_1/k$ or $E_1/(k-1)$. For completeness, the scalar calculation is as follows. By \eqref{eq:Le}, the resulting scalar recurrence is $E_{m+1}=kE_m$ in the identical case, and $E_{m+1}=kE_m+E_1$ in the disjoint case, for $m\ge1$. Apply Lemma~\ref{lem:correction} from level one. It gives $E_1/k$ and
\[
\frac{E_1}{k}+E_1\sum_{m=1}^{\infty}k^{-m-1}
=\frac{E_1}{k-1},
\]
respectively. The topological identification follows from \eqref{eq:known}.
\end{proof}
\noindent\hyperref[cor:two]{Return to the corollary.}\par

\subsection{Proof of Proposition~\ref{prop:return}}
\phantomsection\label{proof:prop:return}
\begin{proof}[Proof of Proposition~\ref{prop:return}]
Both vectors in \eqref{eq:cross} have positive total mass. Equality of their normalizations implies all cross products. Conversely, put $u=A_{N+p}$ and $v=A_N$, and choose $T$ with $v(T)>0$. If $u(T)=0$, the cross products force $u(S)=0$ for every $S$, a contradiction. Thus $u(T)>0$ and $u(S)=u(T)v(S)/v(T)$ for all $S$. This also handles zero coordinates, and proves equality of the normalizations.

Apply the deterministic map $G$ repeatedly to the equal states to get $z_{N+p+j}=z_{N+j}$ for every $j\ge0$. From \eqref{eq:radial}, for any $t>N$,
\[
k^{-t}\log B_t=k^{-N}\log B_N+
\sum_{m=N}^{t-1}k^{-m-1}\log C(z_m).
\]
The finite periodic set of positive factors $C(z_{N+j})$ makes these logarithms bounded, so the tail converges absolutely. Grouping it by the $p$ phases gives \eqref{eq:returnvalue}. The union-count limit exists by $1\le B_{m+1}\le B_m^k$, as shown in Section~\ref{sec:sources}; its identification with $s_I$ under the extra assumptions was also established there. Checking the finite recurrence up to level $N+p$ and the cross products decides the prescribed return certificate.
\end{proof}
\noindent\hyperref[prop:return]{Return to the proposition.}\par

\subsection{Proof of the finite-termination theorem}
\phantomsection\label{proof:thm:termination}
\begin{proof}[Proof of Theorem~\ref{thm:termination}]
\emph{Step 1: finite construction.} There are exactly $D$ nonempty letter subsets and $D^k$ ordered tuples. For each tuple and each parent, examine its finite production set and check all $k$ positions. This computes $F$ without any iteration of words. Each admissible tuple contributes one degree-$k$ monomial to one source coordinate. Repeated monomials are combined by integer addition; alternative productions are not additional contributions.

\emph{Step 2: a bounded stopping time for supports.} Nonnegativity implies $\mathcal{H}_{m+1}=\Gamma(\mathcal{H}_m)$, as proved in Lemma~\ref{lem:support}. Every support is a nonempty subset of the $D$ source types. There are at most $J$ such states. Among $\mathcal{H}_0,\ldots,\mathcal{H}_J$ two must agree, so the first-repeat algorithm makes at most $J$ updates. Determinism makes the resulting cycle exact at all later levels. This step does not require repeated count ratios.

\emph{Step 3: finite exact arithmetic.} The rational Perron system has a unique normalized positive solution by primitivity. Gaussian elimination and clearing denominators terminate, producing $r,Q$. Since $N<J$, computing $A_N$ takes finitely many polynomial evaluations at integer vectors. Every cycle support covers all letters; hence both evaluations in \eqref{eq:lambda} are positive integers and their ratio is a well-defined rational number.

\emph{Step 4: a bounded coefficient test.} Restricted to $h$ variables, both compared polynomials are homogeneous of degree $kQ$. A monomial has an exponent vector of $h$ nonnegative integers summing to $kQ$; the number of such vectors is $\binom{kQ+h-1}{h-1}$. Expand by finite polynomial multiplication and clear the denominator of $\lambda_j$. Comparing these finitely many integer coefficients either proves equality or produces a nonzero coefficient. There are only $p\le J$ phases, so this stage also terminates.

\emph{Step 5: correctness of each output.} If every difference is zero, Theorem~\ref{thm:closure} gives the stated exact entropy formula. If one coefficient is nonzero, the restricted polynomial is not identically zero; it cannot vanish on the entire positive orthant. The equivalence in that theorem therefore proves failure of constancy on that face. This is exactly the claimed negative output. Theorem~\ref{thm:cover} and Corollary~\ref{cor:two} prove success for the listed subclasses. Neither output claims to decide whether another solvable recurrence or an orbit-specific formula exists.
\end{proof}
\noindent\hyperref[thm:termination]{Return to the theorem.}\par

\section{Exact values with partial overlap}\label{sec:examples}

We now realize the closure identities by substitutions and verify their overlaps directly. The same two-type recurrence occurs in two models with different first-level data. Example \ref{ex:disjoint-nonperiodic} gives a disjoint comparison in which the source proportions also never repeat.

\begin{example}[Uniform intermediate covering]\label{ex:uniform}\leavevmode

\smallskip\noindent\emph{1. Model, matrix and the meaning of the coordinates.}
On $\A=\{a,b,c,d\}$, take $k=4$ and
\begin{align*}
\tht(a)=\tht(b)&=\{abcd,abdc,bacd,badc,cdab,cdba,dcab,dcba\},\\
\tht(c)=\tht(d)&=\{abab,abba,baab,baba\}.
\end{align*}
Every production of $a,b$ has one of each letter; every production of $c,d$ has two $a$'s and two $b$'s. Therefore the substitution is semi-compatible, with
\[
M=\begin{pmatrix}1&1&2&2\\1&1&2&2\\1&1&0&0\\1&1&0&0\end{pmatrix},
\qquad R=(1/3,1/3,1/6,1/6)^\top.
\]
Direct multiplication gives $MR=4R$ and $M^2>0$, so the matrix is primitive. Let $U=\{a,b\}$ and $V=\{c,d\}$. At level one the two production groups are disjoint, so $\mathcal{H}_1=\{U,V\}$, with $A_1(U)=8$, $A_1(V)=4$.

Write $u=x(U)$ and $v=x(V)$ for variable face coordinates; their actual level values are $u_m=A_m(U)$ and $v_m=A_m(V)$. The letter counts satisfy $N_m(a)=N_m(b)=u_m$ and $N_m(c)=N_m(d)=v_m$ because no other source type occurs at these levels.

\smallskip\noindent\emph{2. Source patterns, covering multiplicity and the count map.}
Among the sixteen ordered tuples in $\{U,V\}^4$, exactly three have nonempty parent source. The tuples $(U,U,V,V)$ and $(V,V,U,U)$ have parent source $U$, with four eligible productions for each parent $a,b$. The tuple $(U,U,U,U)$ has parent source $V$, with four eligible productions for each parent $c,d$. Thus the support is fixed from level one, and all nonzero covering multiplicities are four. On its face,
\begin{equation}\label{eq:fourmap}
\Pmap_U(u,v)=2u^2v^2,\qquad \Pmap_V(u,v)=u^4.
\end{equation}
The coefficient two comes from two different ordered type tuples, not from four or eight alternative histories.

\smallskip\noindent\emph{3. Observable, initial average and entropy.}
With $r=(2,2,1,1)$ and $Q=6$, $\Lobs(u,v)=u^4v^2$ and $\Lobs\circ\Pmap=16\Lobs^4$. The factor $u^4v^2$ is $\ell_a^2\ell_b^2\ell_c\ell_d$, since $\ell_a=\ell_b=u$ and $\ell_c=\ell_d=v$. Its multiplier is $(2u^2v^2)^4(u^4)^2/(u^4v^2)^4=16$ on the positive face. From the actual initial coordinates $(8,4)$,
\[
E_1=Q^{-1}\log\Lobs(8,4)=\tfrac23\log8+\tfrac13\log4=\tfrac83\log2.
\]
The fixed support means $N=p=1$, while $k=4$. Therefore Theorem~\ref{thm:closure} gives
\[
s_I=\frac14\left(\frac83\log2+\frac{\log16}{6\cdot3}\right)
=\frac{13}{18}\log2.
\]

\smallskip\noindent\emph{4. Check the finite-level counts and the alternative certificate.}
The recurrence gives $u_2=2\cdot8^2\cdot4^2=2048$ and $v_2=8^4=4096$. These imply $E_2=(2/3)\log2048+(1/3)\log4096=(34/3)\log2$. This equals $4E_1+(1/6)\log16$, checking the scalar recurrence with actual counts. In the covering notation, $K$ lists the four parent production counts and $c$ lists their four nonzero covering multiplicities; neither vector lists source-word counts. The covering certificate gives the same value: $K=(8,8,4,4)$, $c=(4,4,4,4)$, and $\sum_aR_a\log(K_a/c_a)=\frac23\log2$. For parents $a,b$, the multiplicity $4$ is strictly between $1$ and $K_a=8$.
\end{example}

\begin{example}[Unequal multiplicities and a nonrepeating orbit]\label{ex:unequal}\leavevmode

\smallskip\noindent\emph{1. Model and the two active source coordinates.}
Use the running substitution
\begin{align*}
\tht(a)=\tht(b)&=\{abcd,abdc,bacd,cdab\},\\
\tht(c)=\tht(d)&=\{abab,abba,baab,baba\}.
\end{align*}
The substitution is semi-compatible, with substitution matrix and normalized Perron vector given by
\[
M=\begin{pmatrix}1&1&2&2\\1&1&2&2\\1&1&0&0\\1&1&0&0\end{pmatrix},\quad
R=(1/3,1/3,1/6,1/6)^\top,\quad M^2>0.
\]
Put $U=\{a,b\}$, $V=\{c,d\}$, $u_m=A_m(U)$ and $v_m=A_m(V)$. These are counts of words with exactly the indicated source set. For $m\ge1$, $N_m(a)=N_m(b)=u_m$ and $N_m(c)=N_m(d)=v_m$. At level one, the common production set of $a$ and $b$ is disjoint from that of $c$ and $d$. $\mathcal{H}_1=\{U,V\}$, and $A_1(U)=A_1(V)=4$.

\smallskip\noindent\emph{2. Unequal covering multiplicities leave the parent sources unchanged.}
The tuple $(U,U,V,V)$ has three eligible productions for each parent $a,b$; $(V,V,U,U)$ has only one. For parents $c,d$, $(U,U,U,U)$ has four. Consequently the uniform covering test fails for $a,b$.

Nevertheless, the parent source sets of the three admissible tuples are unchanged. There are two different ordered patterns producing $U$, each with $u_m^2v_m^2$ divided-word choices, and one producing $V$ with $u_m^4$ choices. Thus $u_{m+1}=2u_m^2v_m^2$, $v_{m+1}=u_m^4$, exactly the map in \eqref{eq:fourmap}, and the polynomial identity $\Lobs\circ\Pmap=16\Lobs^4$ still holds.

\smallskip\noindent\emph{3. Closure of the scalar entropy observable.}
The weights $r=(2,2,1,1)$ have sum $Q=6$; hence $\Lobs=u^4v^2$ and $\Lobs\circ\Pmap=16\Lobs^4$. The support is fixed from $N=1$ with $p=1$, so the multiplier is $\lambda_0=16$. Using the actual initial values $u_1=v_1=4$ gives $E_1=\log\Lobs(4,4)/6=2\log2$. The main theorem therefore gives
\begin{equation}\label{eq:unequalvalue}
s_I=\frac14\left(2\log2+\frac{\log16}{18}\right)
=\frac59\log2.
\end{equation}

\smallskip\noindent\emph{4. Verify that neither set condition holds.}
The substitution satisfies neither of the two set conditions. At the next descendant level, the productions $abcd$ and $abdc$ generate the same nonempty set, because $\tht(c)=\tht(d)$. In contrast, $abcd$ and $cdab$ generate disjoint sets: their first length-four blocks come from the disjoint sets $\tht(a)$ and $\tht(c)$. Thus both a genuine overlap and a genuine separation occur.

\smallskip\noindent\emph{5. Distinguish a closed correction from a returning ratio.}
To verify that full normalized counts never repeat, put $u_m=A_m(U)$, $v_m=A_m(V)$ and
\[
t_m=\log_2(u_m/v_m),\qquad m\ge1.
\]
Equation \eqref{eq:fourmap} gives $t_{m+1}=1-2t_m$, with $t_1=0$. The index $m$ denotes the level; $t_m$ is the base-two logarithm of a positive ratio, not a count. Centering at the fixed value $1/3$ gives $t_{m+1}-1/3=-2(t_m-1/3)$. Since $t_1-1/3=-1/3$, induction yields
\begin{equation}\label{eq:nonperiodic}
t_m=\frac{1-(-2)^{m-1}}3.
\end{equation}
If $t_m=t_q$, then $(-2)^{m-1}=(-2)^{q-1}$; taking absolute values gives $m=q$. The normalized pair is $z_m=(u_m/(u_m+v_m),v_m/(u_m+v_m))$. Its first coordinate determines the ratio by $u_m/v_m=z_m(U)/(1-z_m(U))$. Hence equality of two normalized pairs would force equality of their $t$ values. No ratio and no normalized source vector therefore repeats at levels $m\ge1$. The zero-level support is different from $\mathcal H_1$, so there is no earlier return either. The entropy observable is closed while the full proportion orbit is not periodic.

\smallskip\noindent\emph{6. Check low levels without replacing the identity proof.}
The first three count pairs are
\[
(u_1,v_1)=(4,4),\quad
(u_2,v_2)=(2^9,2^8),\quad
(u_3,v_3)=(2^{35},2^{36}).
\]
Substituting these into $\Lobs=u^4v^2$ verifies the identity at these levels; the polynomial calculation above proves it at every level.
\end{example}

\begin{example}[Disjoint entropy with a nonperiodic proportion orbit]\label{ex:disjoint-nonperiodic}\leavevmode

\smallskip\noindent\emph{1. Model, assumptions and source types.}
Take $\tht(a)=\{aab,aba\}$ and $\tht(b)=\{abb\}$, with $k=3$. Each production of $a$ has two $a$'s and one $b$; the production of $b$ has one $a$ and two $b$'s. Thus
\[
M=\begin{pmatrix}2&1\\1&2\end{pmatrix}>0,\quad
R=(1/2,1/2)^\top,\quad r=(1,1)^\top,\quad Q=2.
\]
This verifies semi-compatibility, primitivity and $Mr=3r$. The three level-one words are different. If level-$m$ word sets from $a,b$ are disjoint, any production from $a$ and the production from $b$ differ at some position, whose descendant blocks have disjoint possible outputs. This proves disjointness at all later levels. The same argument for $aab$ and $aba$ verifies the disjoint set condition for productions of $a$.

\smallskip\noindent\emph{2. Build the recurrence from singleton patterns.}
The only types are $U_a=\{a\}$ and $U_b=\{b\}$. Put $u_m=A_m(U_a)=N_m(a)$ and $v_m=A_m(U_b)=N_m(b)$, with $u_0=v_0=1$. The two ordered patterns $U_aU_aU_b$ and $U_aU_bU_a$ produce $U_a$, each contributing $u_m^2v_m$. The pattern $U_aU_bU_b$ produces $U_b$ and contributes $u_mv_m^2$. Other patterns are inadmissible. Thus
\[
u_{m+1}=2u_m^2v_m,\qquad v_{m+1}=u_mv_m^2.
\]
The first pairs are $(1,1),(2,1),(8,2)$. Division gives $u_{m+1}/v_{m+1}=2u_m/v_m$, so $u_m/v_m=2^m$ and the normalized pair never returns.

\smallskip\noindent\emph{3. Check the polynomial closure and substitute the parameters.}
On this face the letter observables are $\ell_a=u$, $\ell_b=v$ and $\Lobs=uv$. The support is fixed from level zero, so $N=0,p=1$. Direct substitution gives
\[
\Lobs(\Pmap(u,v))=(2u^2v)(uv^2)=2(uv)^3,
\qquad\lambda_0=2.
\]
Since $E_0=0$, the main theorem gives
\[
s_I=E_0+\frac{\log\lambda_0}{Q(k-1)}=\frac{\log2}{2(3-1)}=\tfrac14\log2.
\]
The corollary agrees: $E_1=(\log2)/2$ and $s_I=E_1/(k-1)$. Neither computation assumes periodicity of $u_m/v_m$.

\smallskip\noindent\emph{4. Solve both logarithmic counts to see the changing ratio.}
Define $S_m=\log u_m+\log v_m$ and $D_m=\log u_m-\log v_m$. These auxiliary variables describe the sum and difference of two logarithmic counts, distinct from the earlier one-production denominator $D_{m,a}$. The recurrence gives
\[
S_{m+1}=3S_m+\log2,\qquad D_{m+1}=D_m+\log2,
\qquad S_0=D_0=0.
\]
Therefore $S_m=(3^m-1)\log2/2$ and $D_m=m\log2$. Taking their half-sum and half-difference yields
\[
\log u_m=\left(\frac{3^m-1}{4}+\frac m2\right)\log2,\qquad
\log v_m=\left(\frac{3^m-1}{4}-\frac m2\right)\log2.
\]
The difference term records the nonperiodic ratio. Dividing either logarithm by the word length $3^m$ removes that term and gives the same entropy $\log2/4$.
\end{example}

\section{An explicitly solvable nonperiodic overlap model}\label{sec:binary}

Consider
\begin{equation}\label{eq:binarymodel}
\tht(a)=\{ab,ba\},\qquad \tht(b)=\{ab\}.
\end{equation}
This is semi-compatible with all-one substitution matrix, hence primitive. The rule in \ref{eq:binarymodel} reverses the images in \cite[Example~22]{r13}. We express the known recurrence in source coordinates, solve it explicitly and bound the remainder of the entropy series.

For $m\ge1$ write $U=\{a\}$, $V=\{a,b\}$, $x_m=A_m(U)$ and $y_m=A_m(V)$. Since $\tht(b)\subseteq\tht(a)$, iterating the set substitution shows $\tht^m(b)\subseteq\tht^m(a)$ for every $m\ge1$. Consequently there is no type $\{b\}$ at these levels and $B_m=x_m+y_m$.

\begin{theorem}[Exact binary counts and entropy]\label{thm:binary}
For the substitution \eqref{eq:binarymodel}, and every $m\ge1$,
\begin{align}
\frac{x_m}{y_m}&=\frac1m,\label{eq:binaryratio}\\
y_m&=\prod_{j=1}^{m-1}(1+1/j)^{2^{m-1-j}},\qquad
x_m=y_m/m,\label{eq:binarycounts}\\
B_m&=(1+1/m)y_m.\label{eq:binaryB}
\end{align}
Its inflation and topological entropy are
\begin{equation}\label{eq:binaryentropy}
s_I=h_{\rm top}(X_\tht)
=\sum_{j=1}^{\infty}2^{-j-1}\log(1+1/j).
\end{equation}
Writing $S_q=\sum_{j=1}^q2^{-j-1}\log(1+1/j)$, one has, for every $q\ge1$,
\begin{equation}\label{eq:binarytail}
0<s_I-S_q\le2^{-q-1}\log(1+1/(q+1)).
\end{equation}
\end{theorem}
\noindent\hyperref[proof:thm:binary]{Go to proof.}\par

\begin{example}[Reading finite binary counts and the series remainder]\leavevmode

\smallskip\noindent\emph{1. Model and which words each coordinate counts.}
Take $\tht(a)=\{ab,ba\}$ and $\tht(b)=\{ab\}$, of length $k=2$. The all-one matrix is positive and has $R=(1/2,1/2)^\top$, so the theorem's primitive semi-compatible assumptions hold. At every level $m\ge1$ use types $U=\{a\}$ and $V=\{a,b\}$. The source counts are $x_m=A_m(U)$ and $y_m=A_m(V)$; consequently
\[
N_m(a)=x_m+y_m,\quad N_m(b)=y_m,\quad B_m=x_m+y_m.
\]
In particular $x_m$ is not the whole word count from $a$: it counts only words unavailable from $b$. The four ordered pairs considered in Example \ref{ex 3.14} give $(x_{m+1},y_{m+1})=(x_my_m,x_my_m+y_m^2)$, with $x_1=y_1=1$.

\smallskip\noindent\emph{2. Calculate level four from both the product and the recurrence.}
The theorem says $x_m/y_m=1/m$. For $m=4$ the product index is $j=1,2,3$, and its exponent is $2^{m-1-j}$: these three exponents are four, two and one. Hence
\[
y_4=(1+1)^4(1+1/2)^2(1+1/3)
=2^4(3/2)^2(4/3)=48.
\]
Thus $x_4=y_4/4=12$ and $B_4=60$. As a separate check, the recurrence gives $(x_2,y_2)=(1,2)$ and $(x_3,y_3)=(2,6)$; applying it once more yields $(12,48)$. These are counts of words of length $2^4=16$, so the level-four normalized union count is $\log60/16$.

\smallskip\noindent\emph{3. Identify the truncation index and all three series terms.}
The index $q$ is the number of terms retained in the entropy series, whereas $m$ is the substitution level. To compare with level $m=4$, take $q=m-1=3$. Define
\[
S_3=\tfrac14\log2+\tfrac18\log(3/2)+\tfrac1{16}\log(4/3)
=\frac{\log\bigl(2^4(3/2)^2(4/3)\bigr)}{16}
=\frac{\log48}{16}.
\]
The coefficients are $2^{-j-1}$ at $j=1,2,3$. This equality shows why the finite product for $y_4$ and the truncated entropy series agree after normalization.

\smallskip\noindent\emph{4. Use the tail bound to obtain a rigorous interval.}
At $q=3$, the first omitted index is $j=4$, and the theorem gives
\[
0<s_I-S_3\le2^{-4}\log(1+1/4)=\frac{\log(5/4)}{16}.
\]
Adding the upper error to the truncation yields
\[
\frac{\log48}{16}<s_I\le
\frac{\log48+\log(5/4)}{16}=\frac{\log60}{16}.
\]
The positive tail makes the lower endpoint strict; the upper endpoint coincides with the normalized union count $2^{-4}\log B_4$. For any chosen $q\ge1$, the same calculation uses the explicit finite sum $S_q$ and error $2^{-q-1}\log(1+1/(q+1))$. Increasing $q$ decreases that error to zero, without assuming a periodic count ratio or a finite logarithmic closure.
\end{example}

\phantomsection\label{proof:thm:binary}
\begin{proof}[Proof of Theorem~\ref{thm:binary}]
Theorem~\ref{thm:source}, applied to the four ordered pairs of source sets for this binary model, gives
\begin{equation}\label{eq:binaryrec}
x_{m+1}=x_my_m,\qquad y_{m+1}=x_my_m+y_m^2,
\qquad x_1=y_1=1.
\end{equation}
For clarity, $(U,V)$ permits the production $ab$ of both parents, so its parent source is $V$; $(V,U)$ permits only $ba$, so its parent source is $U$; $(V,V)$ has parent source $V$; $(U,U)$ permits only $aa$, which neither parent produces. This accounts for every ordered tuple and every term in \eqref{eq:binaryrec} without counting histories. Both counts remain positive.

Let $\rho_m=x_m/y_m$. Division in \eqref{eq:binaryrec} gives
\[
\rho_{m+1}=\frac{\rho_m}{1+\rho_m}.
\]
Its reciprocal $t_m=1/\rho_m$ satisfies $t_{m+1}=t_m+1$, $t_1=1$. Hence $t_m=m$ and \eqref{eq:binaryratio} follows. This is an exact nonperiodic orbit, not merely a limit calculation.

Putting $L_m=\log y_m$, the second recurrence becomes
\[
L_{m+1}=2L_m+\log(1+1/m),\qquad L_1=0.
\]
Induction, or successive substitution, yields
\[
L_m=\sum_{j=1}^{m-1}2^{m-1-j}\log(1+1/j).
\]
Indeed multiplying the sum for $L_m$ by two and adding the last term supplies exactly the sum for $L_{m+1}$, with the empty sum handling $m=1$. Exponentiation gives \eqref{eq:binarycounts}, and the ratio gives \eqref{eq:binaryB}.

Now
\[
2^{-m}\log B_m
=\sum_{j=1}^{m-1}2^{-j-1}\log(1+1/j)
+2^{-m}\log(1+1/m).
\]
The last term lies between zero and $2^{-m}\log2$, and tends to zero. The series is absolutely convergent by comparison with $\sum_j2^{-j-1}\log2$. Thus the normalized union-count limit is \eqref{eq:binaryentropy}. The matrix of \eqref{eq:binarymodel} is positive and the substitution is semi-compatible, so the identification in \eqref{eq:known} gives its equality with inflation and topological entropy.

Finally, every omitted term is positive, and for $j\ge q+1$,
\[
\log(1+1/j)\le\log(1+1/(q+1)).
\]
Therefore
\[
0<s_I-S_q
\le\log(1+1/(q+1))\sum_{j=q+1}^{\infty}2^{-j-1}
=2^{-q-1}\log(1+1/(q+1)),
\]
which proves the stated error estimate.
\end{proof}
\noindent\hyperref[thm:binary]{Return to the theorem.}\par

\begin{remark}[The two nonperiodic mechanisms]
Examples~\ref{ex:unequal} and \ref{ex:disjoint-nonperiodic} have nonperiodic type ratios but a closed polynomial entropy observable, and hence a finite logarithmic entropy formula. In Theorem~\ref{thm:binary}, by contrast, the explicit ratio solution produces a nonconstant correction. Indeed $N_m(a)=(1+1/m)y_m$, $N_m(b)=y_m$, and direct use of \eqref{eq:binaryrec} gives
\[
\gamma_{m,a}=\frac{m+2}{m+1},\qquad
\gamma_{m,b}=1,\qquad
\beta_m=\frac12\log\frac{m+2}{m+1}\quad(m\ge1).
\]
This correction is strictly decreasing and is not eventually periodic. The precise output is the explicit convergent series \eqref{eq:binaryentropy}, with the tail bound \eqref{eq:binarytail}; no finite logarithmic expression for that series is asserted.
\end{remark}

\section{Conclusion}\label{sec:conclusion}

Source sets replace overlapping production histories by a finite partition of different inflation words. The resulting polynomial recurrence is exact at every level. For primitive semi-compatible substitutions of constant length, a Perron-weighted polynomial converts this recurrence into an entropy computation whenever its closure identities hold on the actual support cycle. These identities are verified by finite coefficient comparisons, and uniform covering supplies a simpler combinatorial certificate.

The known identical and disjoint formulas are the two extremal covering cases. Intermediate and unequal covering multiplicities are compatible with the same scalar entropy closure. The supports are always eventually periodic. Examples \ref{ex:unequal} and \ref{ex:disjoint-nonperiodic} have constant corrections from level one onward but no repeated normalized state. In Section \ref{sec:binary}, the support stabilizes while the corrections decrease strictly. Exact entropy may follow from polynomial closure even when every normalized state is different, or from an explicitly solved nonperiodic ratio together with a rigorously bounded convergent series. These are sufficient mechanisms for exact computation; no general decision procedure for all exactly solvable substitutions is claimed.

{
\section*{Declarations}

\noindent\textbf{Author contributions.}
All authors contributed equally to this work.

\noindent\textbf{Funding.}
J.-C.~Ban and G.-Y.~Lai are partially supported by the National Science and Technology Council, Taiwan, under grants NSTC~114-2115-M-004-003-MY2 and NSTC~114-2115-M-182-003-MY3, respectively. All authors thank the National Center for Theoretical Sciences for partial support.

\noindent\textbf{Competing interests.}
The authors declare no competing interests.

\noindent\textbf{Data availability.}
No external datasets were used. All examples are specified in the article.

\noindent\textbf{AI-assisted editing.}
ChatGPT assisted with literature search and editorial revision.
\par}


\begin{thebibliography}{99}


\bibitem{r5}
M. Baake, T. Spindeler, and N. Strungaru. Diffraction of compatible random substitutions in one dimension. Indag. Math. (N.S.) 29 (2018), 1031--1071. doi:\href{https://doi.org/10.1016/j.indag.2018.05.008}{10.1016/j.indag.2018.05.008}.

\bibitem{BanChangHuWu2022}
J.-C. Ban, C.-H. Chang, W.-G. Hu, and Y.-L. Wu. Topological entropy for shifts of finite type over $\mathbb{Z}$ and trees. Theoret. Comput. Sci. 930 (2022), 24--32. doi:\href{https://doi.org/10.1016/j.tcs.2022.07.007}{10.1016/j.tcs.2022.07.007}.

\bibitem{r9}
J.-C. Ban, G.-Y. Lai, W.-X. Su, and Y.-L. Wu. Projected systems of tree shifts: Mixing properties, soficity and entropy. Unpublished manuscript. arXiv:\href{https://arxiv.org/abs/2612.44470v1}{2612.44470, 2026}.

\bibitem{ChenWen2019}
J. Chen and Z.-X. Wen. On the abelian complexity of generalized Thue-Morse sequences. Theoret. Comput. Sci. 780 (2019), 66--73. doi:\href{https://doi.org/10.1016/j.tcs.2019.02.014}{10.1016/j.tcs.2019.02.014}.

\bibitem{r14}
G. B. Escolano, N. Mañibo, and E. D. Miro. Mixing properties and entropy bounds of a family of Pisot random substitutions. Indag. Math. (N.S.) 33 (2022), 965--991. doi:\href{https://doi.org/10.1016/j.indag.2022.04.004}{10.1016/j.indag.2022.04.004}.

\bibitem{FelipeMiroSilvestre2026}
B. C. L. Felipe, E. D. P. Miro, and L. S. Silvestre Jr. Dynamics and entropy of dynamical systems arising from two-dimensional random substitutions. Acta Crystallogr. Sect. A 82 (2026), 428--440. doi:\href{https://doi.org/10.1107/S2053273326008351}{10.1107/S2053273326008351}.

\bibitem{r2}
C. Godrèche and J.-M. Luck. Quasiperiodicity and randomness in tilings of the plane. J. Statist. Phys. 55 (1989), 1--28. doi:\href{https://doi.org/10.1007/BF01042590}{10.1007/BF01042590}.

\bibitem{r13}
P. Gohlke. Inflation word entropy for semi-compatible random substitutions. Monatsh. Math. 192 (2020), 93--110. doi:\href{https://doi.org/10.1007/s00605-020-01380-0}{10.1007/s00605-020-01380-0}.

\bibitem{r7}
P. Gohlke and A. Mitchell. A classification of intrinsic ergodicity for recognisable random substitution systems. Comm. Math. Phys. 407 (2026), article 78. doi:\href{https://doi.org/10.1007/s00220-026-05602-8}{10.1007/s00220-026-05602-8}.

\bibitem{r16}
P. Gohlke, A. Mitchell, D. Rust, and T. Samuel. Measure theoretic entropy of random substitution subshifts. Ann. Henri Poincaré 24 (2023), 277--323. doi:\href{https://doi.org/10.1007/s00023-022-01212-x}{10.1007/s00023-022-01212-x}.

\bibitem{r8}
P. Gohlke, A. Mitchell, D. Rust, and T. Samuel. Rauzy fractals of random substitutions. Adv. Math. 485 (2026), article 110713. doi:\href{https://doi.org/10.1016/j.aim.2025.110713}{10.1016/j.aim.2025.110713}.

\bibitem{r12}
P. Gohlke, D. Rust, and T. Spindeler. Shifts of finite type and random substitutions. Discrete Contin. Dyn. Syst. 39 (2019), 5085--5103. doi:\href{https://doi.org/10.3934/dcds.2019206}{10.3934/dcds.2019206}.

\bibitem{r15}
P. Gohlke and T. Spindeler. Ergodic frequency measures for random substitutions. Studia Math. 255 (2020), 265--301. doi:\href{https://doi.org/10.4064/sm181026-14-8}{10.4064/sm181026-14-8}.

\bibitem{r6}
D. Koslicki. Substitution Markov Chains with Applications to Molecular Evolution. Ph.D. thesis, Pennsylvania State University, 2012. \url{https://etda.libraries.psu.edu/files/final_submissions/7079}.

\bibitem{r4}
A. Mitchell. On word complexity and topological entropy of random substitution subshifts. Proc. Amer. Math. Soc. 152 (2024), 4361--4377. doi:\href{https://doi.org/10.1090/proc/16893}{10.1090/proc/16893}.

\bibitem{r17}
A. Mitchell and A. Rutar. Multifractal analysis of measures arising from random substitutions. Comm. Math. Phys. 405 (2024), article 63. doi:\href{https://doi.org/10.1007/s00220-023-04895-3}{10.1007/s00220-023-04895-3}.

\bibitem{Pansiot1984}
J.-J. Pansiot. Complexité des facteurs des mots infinis engendrés par morphismes itérés. In: Automata, Languages and Programming, Lecture Notes in Computer Science 172, Springer, 1984, 380--389. doi:\href{https://doi.org/10.1007/3-540-13345-3_34}{10.1007/3-540-13345-3\_34}.

\bibitem{PetersenSalama2018}
K. Petersen and I. Salama. Tree shift topological entropy. Theoret. Comput. Sci. 743 (2018), 64--71. doi:\href{https://doi.org/10.1016/j.tcs.2018.05.034}{10.1016/j.tcs.2018.05.034}.

\bibitem{r1}
M. Queffélec. Substitution Dynamical Systems --- Spectral Analysis. 2nd ed., Lecture Notes in Mathematics 1294, Springer, 2010. doi:\href{https://doi.org/10.1007/978-3-642-11212-6}{10.1007/978-3-642-11212-6}.

\bibitem{r3}
D. Rust and T. Spindeler. Dynamical systems arising from random substitutions. Indag. Math. (N.S.) 29 (2018), 1131--1155. doi:\href{https://doi.org/10.1016/j.indag.2018.05.013}{10.1016/j.indag.2018.05.013}.

\bibitem{TanWenZhang2019}
B. Tan, Z.-X. Wen, and Y. Zhang. Calculation of the complexities of substitutive sequences over a binary alphabet (in Chinese). Sci. Sin. Math. 49 (2019), 1675--1686. doi:\href{https://doi.org/10.1360/N012018-00269}{10.1360/N012018-00269}.

\end{thebibliography}
\end{document}